\pdfoutput=1
\documentclass[12pt,a4paper]{article}

\usepackage[T1]{fontenc}
\usepackage[british]{babel}
\usepackage{lmodern}
\usepackage{amsmath,amssymb,amsthm}
\usepackage[a4paper,margin=25mm]{geometry}
\usepackage{microtype}
\usepackage{booktabs}
\usepackage{array}
\usepackage[numbers,sort&compress]{natbib}
\usepackage{tikz}
\usetikzlibrary{arrows.meta,patterns}
\usepackage{caption}
\usepackage{xurl}
\usepackage{upquote}
\usepackage[hidelinks]{hyperref}
\usepackage{doi}

\newif\ifanonymous
\anonymousfalse
\newcommand{\studio}{\ifanonymous the companion software\else
  Diffusion Attribution Studio~\cite{StudioGitHub}\fi}

\hypersetup{
  pdftitle={Sharp identification bounds for diffusion rates in cyclic relative measurements},
  pdfsubject={Identification of diffusion rates from cyclic relative measurements},
  pdfkeywords={partial identification, diffusion rates, cyclic relative measurements, Brownian motion, covariance decomposition, semidefinite programming},
  pdfdisplaydoctitle=true}
\ifanonymous\else\hypersetup{pdfauthor={Shubhobrata Rudra}}\fi

\definecolor{slate}{HTML}{1E4E4A}
\definecolor{copper}{HTML}{A25B35}
\definecolor{tealtint}{HTML}{DCE8E5}
\definecolor{warmtint}{HTML}{F4E4D3}

\newtheorem{theorem}{Theorem}[section]
\newtheorem{proposition}[theorem]{Proposition}
\newtheorem{corollary}[theorem]{Corollary}
\theoremstyle{definition}
\newtheorem{example}[theorem]{Example}
\numberwithin{equation}{section}

\newcommand{\R}{\mathbb R}
\newcommand{\E}{\mathbb E}
\newcommand{\one}{\mathbf 1}
\newcommand{\calib}{\mathrm{cal}}
\newcommand{\uncal}{\mathrm{unc}}
\newcommand{\Ac}{\mathcal A_{\calib}}
\newcommand{\Au}{\mathcal A_{\uncal}}

\newcommand{\Tu}{\mathcal T_{\uncal}}
\newcommand{\wc}{\omega_{\calib}}
\newcommand{\wu}{\omega_{\uncal}}
\DeclareMathOperator{\Cov}{Cov}
\DeclareMathOperator{\Var}{Var}
\DeclareMathOperator{\diag}{diag}
\DeclareMathOperator{\tr}{tr}
\DeclareMathOperator{\spn}{span}
\DeclareMathOperator{\ran}{ran}

\title{Sharp identification bounds for diffusion rates\\
in cyclic relative measurements}
\ifanonymous
\author{Author details withheld for double-anonymous review}
\else
\author{Shubhobrata Rudra\\[2pt]
\small National Institute of Technology Rourkela, Rourkela 769008, Odisha, India\\
\small E-mail: \href{mailto:rudras@nitrkl.ac.in}{rudras@nitrkl.ac.in}\quad
ORCID: \href{https://orcid.org/0000-0002-5130-8254}{0000-0002-5130-8254}}
\fi
\date{}

\begin{document}
\maketitle

\begin{abstract}
Interchanging two distinct diffusion rates on reciprocal links can preserve
the joint law of all labelled readings. We characterise law-preserving rate
changes on directed cycles with independent Gaussian edge sources and a
known temporal covariance kernel. Each edge reading combines a source,
a vertex offset difference, a response to a common field and readout noise.
The offsets and field are jointly independent of the sources. A positive
mean-square budget bounds increments of the projected edge disturbance
and the field at two lags. The readout is independent of these processes,
with constant covariance and zero cross-covariance between frames.
With field units fixed, \(\rho\) is the distance from the summed field
response to the span of the reference responses. For \(\rho>0\), a rate
change preserves some joint law precisely when the positive and negative
spectral masses of the transformed covariance change satisfy coupled
semidefinite constraints in time.
For exposure-averaged Brownian sources with at least three frames, every
admissible law identifies every rate precisely when \(\rho=0\).
At fixed dimension, sampling parameters and budget, the worst-case width
decreases quadratically for the total rate and linearly for each fixed
non-zero contrast as \(\rho\downarrow0\). For three Brownian frames and
\(\rho>0\), we derive the exact ratios of uncalibrated to calibrated widths
for the total and balanced group contrasts. The uncalibrated set of rate
changes is then convex but non-closed.
\end{abstract}

\begingroup\raggedright\noindent\textbf{Keywords:} partial identification,
diffusion rates, cyclic relative measurements, Brownian motion, covariance
decomposition, semidefinite programming\par\endgroup

\section{Introduction and reciprocal measurements}\label{sec:intro}

\begin{figure}[t]
\centering
\begin{tikzpicture}[x=1pt,y=1pt,font=\footnotesize,inner sep=1pt,
  site/.style={draw=black!70,fill=white,circle,minimum size=13pt,
     font=\scriptsize,inner sep=0pt,line width=.45pt},
  flow/.style={-{Stealth[length=4pt]},line width=.9pt},
  axis/.style={-{Stealth[length=3.4pt]},line width=.42pt},
  lead/.style={line width=.35pt,black!70}]
  \node at (0,52) {\textbf{(a)}};
  \foreach \x/\upcolour/\downcolour/\up/\down/\gap in
    {47/slate/copper/{b+g}/b/{g},148/copper/slate/b/{b+g}/{-g}} {
    \begin{scope}[shift={(\x,4)}]
      \node[site] (A) at (-30,0) {\(1\)};
      \node[site] (B) at ( 30,0) {\(2\)};
      \draw[flow,\upcolour] (A.40) to[out=40,in=140]
        node[above=1.7pt,midway] {\(\up\)} (B.140);
      \draw[flow,\downcolour] (B.220) to[out=220,in=320]
        node[below=1.7pt,midway] {\(\down\)} (A.320);
      \node at (0,-37) {\(D_1-D_2=\gap\)};
    \end{scope}
  }
  \node at (97.5,4) {\(\longleftrightarrow\)};
  \draw[black!25,line width=.35pt] (200,-56) -- (200,58);
  \begin{scope}[shift={(290,0)}]
    \def\U{55}
    \node at (-82,52) {\textbf{(b)}};
    \pgfmathsetmacro{\rA}{0.6}
    \pgfmathsetmacro{\wA}{2*\rA*\rA/(2+\rA*\rA)}
    \pgfmathsetmacro{\hA}{sqrt(2)*\rA}
    \pgfmathsetmacro{\rB}{0.25}
    \pgfmathsetmacro{\wB}{2*\rB*\rB/(2+\rB*\rB)}
    \pgfmathsetmacro{\hB}{sqrt(2)*\rB}
    \filldraw[fill=tealtint,draw=slate,line width=.55pt]
      plot[domain=-\wA:\wA,samples=121]
        ({\U*\x},{\U*sqrt(max(0,(\rA*\rA-abs(\x))*(2-abs(\x))))})
      -- plot[domain=\wA:-\wA,samples=121]
        ({\U*\x},{-\U*sqrt(max(0,(\rA*\rA-abs(\x))*(2-abs(\x))))})
      -- cycle;
    \filldraw[fill=warmtint,draw=copper!90!black,line width=.8pt]
      plot[domain=-\wB:\wB,samples=81]
        ({\U*\x},{\U*sqrt(max(0,(\rB*\rB-abs(\x))*(2-abs(\x))))})
      -- plot[domain=\wB:-\wB,samples=81]
        ({\U*\x},{-\U*sqrt(max(0,(\rB*\rB-abs(\x))*(2-abs(\x))))})
      -- cycle;
    \draw[axis] (-40,0) -- (44,0) node[right] {\(s\)};
    \draw[axis] (0,-56) -- (0,58) node[above] {\(t\)};
    \draw[line width=.35pt] ({\U*\wA},-2) -- ({\U*\wA},2);
    \draw[line width=.35pt] ({-\U*\wA},-2) -- ({-\U*\wA},2);
    \node[below right=0.5pt,font=\scriptsize] at ({\U*\wA},-1) {\(\tfrac{18}{59}\)};
    \foreach \h/\col in {\hA/slate,\hB/copper!90!black} {
      \fill[\col] (0,{\U*\h}) circle (1.7pt);
      \fill[\col] (0,{-\U*\h}) circle (1.7pt);
    }
    \node[left=2pt,font=\scriptsize] at (0,{\U*\hA}) {\(0.6\sqrt2\)};
    \draw[lead] (0,{-\U*\hB}) -- (-24,{-\U*\hB-10})
      node[left=1pt,font=\scriptsize,text=black] {\(-0.25\sqrt2\)};
    \draw[lead] ({\U*0.18},{\U*sqrt((\rA*\rA-0.18)*(2-0.18))}) -- (40,44)
      node[right,slate] {\(\rho=0.6\)};
    \draw[lead] ({\U*0.03},{\U*sqrt((\rB*\rB-0.03)*(2-0.03))}) -- (40,22)
      node[right,copper!90!black] {\(\rho=0.25\)};
  \end{scope}
\end{tikzpicture}
\caption{(a) Two rate assignments with opposite rankings and a common total.
(b) Calibrated rate changes \(d=D'-D\) for \(k=2\) that are compatible with a
common law, in the coordinates \((s,t)=(v_2/M)(d_1+d_2,\,d_1-d_2)\), for
\(\rho=0.6\) and \(\rho=0.25\) with at least three Brownian frames. Both axes
share one scale. The total is confined to \(|s|\le2\rho^2/(2+\rho^2)\), whereas
the difference reaches \(t=\pm\sqrt2\,\rho\) at \(s=0\); the filled points are
the equal-total exchanges of maximal size, \(g=g_{\max}\). The exact sections
are derived in supplementary section~\ref{sec:two}.}
\label{fig:ranking}
\end{figure}
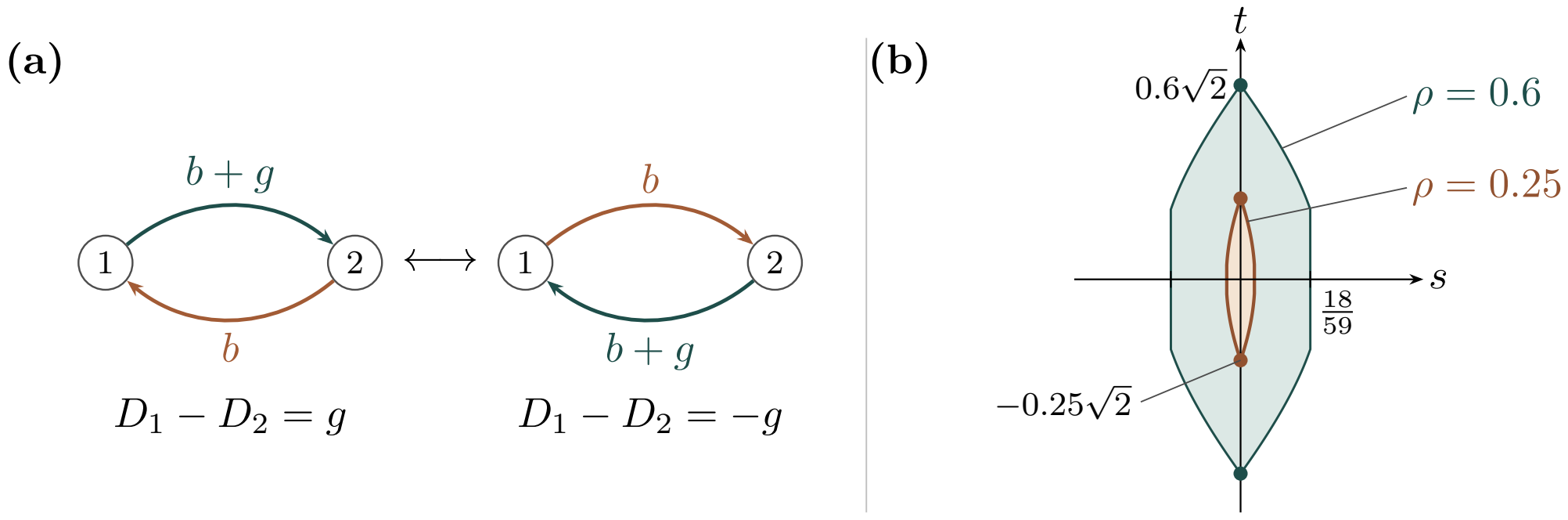

On two reciprocal links, the rate assignments \(D=(b+g,b)\) and \(D'=(b,b+g)\)
reverse the ranking whilst preserving the total \(2b+g\), where \(b\ge0\) and
\(g>0\) (figure~\ref{fig:ranking}(a)). The two links carry independent
Brownian sources. Each reading adds to its source an offset difference,
a response to a common field and a readout error. The offset differences
cancel on summation, leaving a source term whose law depends on the rates
only through their sum.

Equal totals alone do not imply equality in law of the labelled records.
To conceal the exchange, admissible disturbances must compensate for the
change in the two source covariances whilst preserving the joint law of both
link readings and all reference measurements. At any such law the ranking
is unidentified.

We ask how far apart two non-negative rate vectors can be when they generate
the same joint observation law. Write \(\rho\) for the distance of the summed
field response from the span of the reference responses. Let \(M>0\) bound
the mean-square cost of the lag-one and lag-two increments in~\eqref{eq:budget},
and let \(v_2\) denote the unit-rate increment variance over two frame spacings.
Suppose the sources are exposure-averaged Brownian motions, the readout
covariance is known and the independence conditions of
section~\ref{sec:model} hold. For each fixed frame count \(N\ge3\), the two
assignments share some joint law of the readings if and only if
\begin{equation}\label{eq:gmax}
 g\le g_{\max}=\frac{\rho M}{\sqrt{2}\,v_2}.
\end{equation}
At complete reference coverage the threshold vanishes and both rates are
identified. Any positive mismatch permits a ranking reversal, with maximal
gap proportional to \(\rho\). Section~\ref{sec:widths} derives this threshold
from theorem~\ref{thm:reduction}.

In a statistical inverse problem, a functional is identifiable if distinct
values always give distinct observation laws~\cite{EvansStark2002}.
Here the unknowns are the edge rates, and the nuisance consists of the
offsets, field and readout errors. All rate vectors compatible with a given
law form its identified set~\cite{Manski2003}. Strict confidence bounds
in statistical inverse problems range over a data-dependent confidence
set of models~\cite{EvansStark2002}. Our widths measure the extent of the
identified set in a prescribed direction, taking the supremum over
admissible observation laws.

The closest measurement problems come from time metrology, where clocks are
compared through differences of their readings. The observable is then the
covariance of the differences from a reference clock. Gray and Allan separate
the individual instabilities of three oscillators from the three pairwise
difference variances, assuming that their frequency-modulation noises are
mutually uncorrelated~\cite{GrayAllan1974}. For three collocated geophysical
data sets, the three observable residual covariances determine the three error
variances once the three error cross-covariances are set to
zero~\cite[sections~2 and~4.1]{VogelMenard2023}. Vanishing error
cross-covariances suffice for this calculation. Mutual independence imposes
a stronger condition. When clock noises may be correlated, the
covariance of the differences leaves the clock covariance matrix non-unique, and
positive definiteness restricts it to a compatible
domain~\cite{TavellaPremoli1994}. A single member of that domain can then be
selected by an auxiliary criterion, such as minimal global correlation among the
clocks~\cite{PremoliTavella1993}. Here the object of interest is the
diameter of the projected identified set when the disturbance must also
respect temporal increment constraints.

A recent preprint compares two methods for estimating the noise parameters
of second-order clock models from phase differences between a pivot clock
and the other clocks~\cite[sections~IV and~VI]{Dunik2026}. In these clock
problems the unknowns are attached to the vertices, and signed
differences telescope round any cycle. Here the vertex offsets are the
nuisance, and the unknown edge sources survive summation round the cycle.
Tracer distances, by contrast, are unsigned and need not telescope. For three
independent tracers, the three pairwise sums of diffusivities determine
the individual diffusivities~\cite[section~5]{PonischZaburdaev2018}.

In network tomography, link loads are sums of origin--destination flows through a
known routing operator. In the flow-covariance model of Singhal and
Michailidis, the flow covariance is identified from the link loads whenever
certain matrices built from the routing operator have full rank. When this rank
condition fails, Gaussian flows with different admissible covariances produce
equal laws of the link loads~\cite[section~4.1]{SinghalMichailidis2007}. The ambiguity
there comes from the rank of a known linear operator. In experimental
aeroacoustics, the idealised noise-free covariance of the measured field
determines the power of a spatially uncorrelated source~\cite{HohageRaumerSpehr2020}.
For positive mismatch, the spatial map \(L\) in~\eqref{eq:L} is invertible
on edge-source coordinates. The observation model still has a kernel,
since a common shift of all vertex offsets leaves every reading unchanged.
The source rates enter through the covariance. Changes in this covariance
can be offset by admissible disturbances and, without calibration, by
changes in readout covariance.

For \(\rho>0\), theorem~\ref{thm:reduction} gives an exact test for such
compensation. A rate change preserves some joint law if and only if the positive and
negative spectral masses of its transformed source-covariance change satisfy
a coupled temporal feasibility problem. Necessity follows from covariance
constraints. Explicit Gaussian models with a common law establish sufficiency.
Section~\ref{sec:reduction} compares the resulting widths with
worst-case estimation in the Frisch scheme~\cite{Ning2015} and sensitivity
analysis under partial observation~\cite{GSell2014}.
Theorem~\ref{thm:widths} gives sharp widths for the total and balanced
contrasts. For fixed dimension, kernel, budget and direction, the finite
widths of totals and contrasts decay at different orders as \(\rho\downarrow0\).
Theorem~\ref{thm:three} and corollary~\ref{cor:loss} quantify the effect
of readout calibration for Brownian sources.

The same Brownian pair shows how references should be chosen. Suppose that the
field lives on the unit interval, that the two links have weights \(1-s\) and
\(s\), and that a single reference has weight \(1+0.1(2s-1)\). A second reference with weight
\(2s-1\) removes the ambiguity completely, whereas a second reference with
weight \(6s^2-6s+1\) enlarges the reference span without changing any width
(section~\ref{sec:design}). In this example a reference is better judged by its
alignment with the residual field response than by its linear independence from
the references already present.

\section{Observation model and identification at a fixed law}\label{sec:model}

\subsection{Observations, nuisance processes and unknown rates}

On a directed cycle with \(k\ge2\) edges, \(q\ge0\) references and \(N\ge3\)
frames, let \(Y_{e,n}\) and \(Z_{j,n}\) denote the readings on edge \(e\) and
reference \(j\) at frame \(n\). Edge \(e\) runs from vertex \(e\) to vertex
\(e+1\), and the condition \(p_{k+1,n}=p_{1,n}\) below closes the cycle. Write
\(X_{e,n}\) for the source, \(p_{e,n}\) for the offset at vertex \(e\), \(F_n\)
for the field and \(\eta_{e,n},\xi_{j,n}\) for the readout errors. The
observations and edge disturbances satisfy
\begin{equation}\label{eq:model}
\begin{aligned}
 Y_{e,n}&=X_{e,n}+u_{e,n}+\eta_{e,n},
 &Z_{j,n}&=\langle g_j,F_n\rangle+\xi_{j,n},\\
 u_{e,n}&=p_{e+1,n}-p_{e,n}+\langle w_e,F_n\rangle,
 &p_{k+1,n}&=p_{1,n}.
\end{aligned}
\end{equation}
The field responses \(w_e,g_j\) belong to a real Hilbert space \(H\).

The unknowns are the rates. The source records \(X_{e,\cdot}\) are independent
centred Gaussian vectors with covariances \(D_eK\), where \(D_e\ge0\) and
\(0\ne K\succeq0\) is known. The nuisance consists of the offsets, the field and
the readout. The offsets and field are square-integrable, with \(F_n\) strongly
measurable, and are jointly independent of the sources. Apart from these
conditions and the increment budget below, their laws are unrestricted; in
particular they need not be Gaussian or centred. The centred readout vectors
\(\zeta_n=(\eta_n,\xi_n)\) are independent of the source, offset and field
processes, with \(\Cov(\zeta_n,\zeta_m)=\mathbf 1_{\{n=m\}}\Sigma\). Readout
errors of distinct frames are thus uncorrelated, a condition weaker than
independence across frames; the arguments below use only this property of the
readout over time. Only the sources are assumed Gaussian. Calibration fixes
\(\Sigma\succeq0\), which may otherwise differ between competing models. It
parallels the case of known measurement-noise covariance in the
measurement-difference analysis of linear systems with unknown inputs, where
rank conditions decide whether the process-noise covariance is
identifiable~\cite{Kong2023}.

Our leading example of \(K\) is exposure-averaged Brownian sampling. For frame
spacing \(\Delta\) and exposure \(0<\tau\le\Delta\), \(X_{e,n}\) averages
\(\sqrt{2D_e}\,W_e(t)\) over \([n\Delta,n\Delta+\tau]\) for independent standard
Brownian motions \(W_e\). Averaging \(2\min(t,u)\) yields
\begin{equation}\label{eq:brownian}
 K=K^{(0)}+\tau(\one_N\one_N^\top-I_N/3),
 \quad K^{(0)}_{ij}=2\Delta\min(i,j),
 \quad v_m=2(m\Delta-\tau/3),
\end{equation}
where \(v_m\) is the unit-rate lag-\(m\) increment variance. Off the diagonal
the minimum is the earlier time, whilst
\(\int_0^\tau\int_0^\tau\min(s,t)\,ds\,dt=\tau^3/3\) fixes the diagonal
(supplementary section~\ref{sec:exposure}). In single-particle tracking the
same averaging describes motion blur, which shortens the effective Brownian lag
by \(\tau/3\)~\cite[equation~(14)]{SavinDoyle2005}. The resulting displacement
covariances~\cite{Berglund2010} underlie covariance-based estimators of a
diffusion coefficient from one trajectory~\cite[section~III.C]{Vestergaard2014}.
Here the averaging serves only to fix \(K\). Theorems~\ref{thm:reduction}
and~\ref{thm:widths} apply to general known kernels under their respective
hypotheses, and section~\ref{sec:brownian} specialises them to~\eqref{eq:brownian}.

\subsection{Increment budget, cyclic cancellation and mismatch}

Put \(h=\sum_e w_e\), \(G=\spn\{g_1,\ldots,g_q\}\) with \(G=\{0\}\) if \(q=0\),
and \(r=h-\Pi_Gh\), where \(\Pi_G\) projects orthogonally onto \(G\). The
mismatch is \(\rho=\|r\|_H\), with the field units fixed throughout. Rescaling
the field by a constant and its responses inversely leaves every reading
unchanged. It rescales \(\rho\) and the cost of field disturbances, so \(\rho\)
carries meaning only once these units are fixed.

Write \(\one=\one_k\) and \(P=I_k-\one\one^\top/k\). Let \(f_n\) denote the
\(n\)th coordinate vector of \(\R^N\), put
\(\mathcal J=\{f_{n+m}-f_n:m=1,2,\ 1\le n\le N-m\}\) and write
\(\delta_\ell U=\sum_n\ell_nU_n\) for a record \(U\). For a fixed \(M>0\), the
disturbance obeys the increment budget
\begin{equation}\label{eq:budget}
 \E\!\left[\|P\delta_\ell u\|_2^2+
           \|\delta_\ell F\|_H^2\right]\le M
 \qquad(\ell\in\mathcal J).
\end{equation}
The budget limits changes in the projected edge disturbance \(Pu\) and
the field over one or two frame spacings. It places no restriction on their levels,
and no other increments are tested.

For \(\gamma\) with \(\sum_j\gamma_jg_j=\Pi_Gh\), cyclic cancellation leaves the
residual
\begin{equation}\label{eq:residual}
 R_n=\one^\top Y_n-\gamma^\top Z_n
     =\one^\top X_n+\langle r,F_n\rangle+\epsilon_n,
 \qquad
 \epsilon_n=\one^\top\eta_n-\gamma^\top\xi_n .
\end{equation}
Summing round the cycle removes the offsets because their differences
telescope, and subtracting the reference combination removes the part of the
summed field response that the references see. The field survives in the
residual only through \(\langle r,F_n\rangle\), with \(\|r\|_H=\rho\).

\subsection{Identified sets, law-preserving changes and widths}\label{sec:objects}

Fix the responses, field units, \(K\), \(M\), the number of frames \(N\ge3\) and
the readout convention \(a\in\{\calib,\uncal\}\). Under calibration
(\(a=\calib\)) the readout covariance \(\Sigma\) is a fixed constant of the
model class, common to any two models being compared. Without calibration
(\(a=\uncal\)) each model may carry its own \(\Sigma\). The frame number is fixed
within each statement. The sets below refer to laws of \(N\) frames, and no
single law of an infinite record is asserted.

Three objects are distinguished. For each admissible joint law \(Q\) of all
labelled readings \((Y,Z)\), the identified set \(\mathcal D_a(Q)\) collects the
rate vectors of all admissible models that generate \(Q\). The set
\(\mathcal A_a\) of law-preserving changes is the union over laws of the
within-law differences \(\mathcal D_a(Q)-\mathcal D_a(Q)\). For
\(c\in\R^k\), the width \(\omega_a(c)\) is the supremum of \(|c^\top d|\) over
\(\mathcal A_a\):
\begin{equation}\label{eq:width}
 \mathcal A_a=\bigcup_Q
     \bigl(\mathcal D_a(Q)-\mathcal D_a(Q)\bigr),
 \qquad
 \omega_a(c)=\sup_{d\in\mathcal A_a}|c^\top d|.
\end{equation}
Thus the width \(\omega_a(c)\) is the supremum over laws of the diameter of
\(c^\top\mathcal D_a(Q)\).

Within each comparison the two models must induce the same law.
Between comparisons the law may vary. Thus \(\mathcal A_a\) contains every
change that some admissible law conceals. The supremum in~\eqref{eq:width}
need not be attained. Even for Brownian records with positive mismatch, a
particular law can identify every rate.

\begin{proposition}[Identification at a fixed law]\label{prop:singleton}
Fix \(\rho>0\), a strictly positive Brownian rate vector \(D\) and either
readout convention, with any prescribed \(\Sigma\succeq0\) under calibration.
There exists a Gaussian recording law that identifies \(D\). There also
exist Gaussian recording laws at the same \(D\) that do not identify it.
\end{proposition}

The proof, in appendix~\ref{app:singleton}, uses the realisation of
section~\ref{sec:reduction}. The identifying law spends the whole increment
budget on a single step of the disturbance between the second and third frames.
The other laws in this family leave part of the budget unused. A positive
width is a statement about the model class and cannot be read as a
law-specific uncertainty interval.

\section{Law-preserving rate changes}\label{sec:reduction}

\subsection{Spatial coordinates and two spectral masses}

For \(\rho>0\), equip \(E=\R\oplus\one^\perp\) with its Euclidean product inner
product and define
\begin{equation}\label{eq:L}
 Lx=(\one^\top x/\rho,Px),\qquad
 L^{-1}(a,b)=b+\rho a\one/k,\qquad
 S(d)=L\diag(d)L^* .
\end{equation}
The first coordinate of \(Lx\) is the summed source divided by \(\rho\), as the
residual~\eqref{eq:residual} sees it after the same division. The second is the
cyclic contrast seen by the projected readings \(PY_n\). Thus
\(S(D)\otimes K\) is the covariance of the transformed source term, and
\(S(d)\otimes K\) is the change produced by \(d\). Retaining \(Z_n\), the
observation coordinates \((R_n/\rho,PY_n,Z_n)\) determine the readings by
\[
 Y_n=PY_n+\one(R_n+\gamma^\top Z_n)/k .
\]
Recovering \(Y_n\) from these coordinates leaves the decomposition into
source and disturbance unresolved.

For a self-adjoint matrix \(C\), let \(C_+\) denote its positive part, and set
\begin{equation}\label{eq:masses}
 p_s(d)=\tr\bigl((sS(d))_+\bigr),\quad s=\pm1,\qquad
 \Gamma(d)=\max\{p_+(d),p_-(d)\}.
\end{equation}
Since \(S(d)\) is a difference of positive semidefinite matrices, the two
spectral masses are the two terms of the generalised trace
distance~\cite[definition~1]{Tomamichel2010}. This gives the identity
\(2\Gamma(d)=\|S(d)\|_*+|\tr S(d)|\), where \(\|\cdot\|_*\) is the nuclear norm.
Since \(L\) is invertible, \(\Gamma\) is a norm on \(\R^k\).

The masses capture the spatial obstruction for the following reason. Two models
with rates \(D\) and \(D'\) can share a law only if their disturbance
covariances differ, up to a white readout term, by exactly \(S(d)\otimes K\).
Summing the diagonal temporal blocks over the positive and negative
eigenspaces of \(S(d)\), with the models interchanged for the negative
group, gives two covariance differences. Without calibration each may include a white
readout term. The selected increment variances bound the cost from below, and
the construction below realises the two masses \(p_+(d)\) and \(p_-(d)\)
without additional cost.

Write \(Q_\ell(C)=\ell^\top C\ell\) and \(v_*=\max_{\ell\in\mathcal
J}Q_\ell(K)\), with \(v_*=v_2\) for~\eqref{eq:brownian}. The temporal region
\(\mathcal T_a\subseteq\R_+^2\) consists of the pairs \((t_+,t_-)\) admitting
\(N\times N\) positive semidefinite matrices \(A_s,B_s\) and scalars \(z_s\)
with
\begin{equation}\label{eq:temporal}
 A_s-B_s+z_sI_N=t_sK\quad(s=\pm1),\qquad
 Q_\ell(A_s+B_{-s})\le M\quad(s=\pm1,\ \ell\in\mathcal J).
\end{equation}
Under calibration \(z_s=0\); otherwise \(z_s\in\R\). The matrices \(A_s\) and
\(B_s\) stand for the temporal covariances that the two models devote to the
eigenspaces of sign \(s\). The scalar \(z_s\) stands for the corresponding
difference of white readout variances, which calibration forbids.

\subsection{The reduction theorem and an equal-law witness}

\begin{theorem}[Exact reduction]\label{thm:reduction}
If \(\rho=0\), then \(\Ac=\{0\}\), whereas
\(\Au=\{0\}\) unless \(K\) is a scalar multiple of \(I_N\),
in which case \(\Au=\R^k\).

If \(\rho>0\), then
\begin{equation}\label{eq:exact}
 d\in\mathcal A_a
 \quad\Longleftrightarrow\quad
 (p_+(d),p_-(d))\in\mathcal T_a,
 \qquad
 \Ac=\{d:v_*\Gamma(d)\le M\}.
\end{equation}
For every \(D,D'\ge0\) with \(D'-D\in\mathcal A_a\),
centred Gaussian models at \(D,D'\) realise the same joint
recording law.
\end{theorem}

\begin{proof}
If \(\rho=0\), independence and \eqref{eq:residual} give
\[
 \bigl(\Cov(R_i,Y_{e,j})\bigr)_{i,j=1}^N
 =D_eK+\Cov(\epsilon_n,\eta_{e,n})I_N .
\]
Under calibration the scalar term is known and \(K\ne0\).
Without calibration, if \(K\) and \(I_N\) are linearly independent,
both coefficients are identified.
For \(D=D'\) one may use identical Gaussian models. Without calibration,
if \(K=\lambda I_N\), take zero disturbances and give edge
\(e\) independent Gaussian readout variance
\(\lambda(\max\{D_e,D'_e\}-D_e)\) at \(D\), and analogously
at \(D'\), with zero reference readout.

For \(\rho>0\), put \(r_0=r/\rho\). The transformed observations
\((R_n/\rho,PY_n)\) have source term \(LX_n\), readout
\((\epsilon_n/\rho,P\eta_n)\) and disturbance
\(V_n=(\langle r_0,F_n\rangle,Pu_n)\).
For every \(\delta=\delta_\ell\), \(\ell\in\mathcal J\), orthogonal
projection and the variance identity give
\[
\begin{aligned}
 \E\bigl[\|P\delta u\|_2^2+\|\delta F\|_H^2\bigr]
 &=\tr\Cov(\delta V)+\|\E\delta V\|_E^2\\
 &\quad+\E\|(I-r_0r_0^*)\delta F\|_H^2 .
\end{aligned}
\]
Thus \(\E\|\delta V\|_E^2\le M\) by \eqref{eq:budget}.
Conversely, any square-integrable \(V_n=(a_n,b_n)\in E\)
with these bounds can be taken independently of the sources and readout
and realised by
\begin{equation}\label{eq:realisation}
 F_n=a_nr/\rho,\qquad u_n=L^{-1}V_n .
\end{equation}
Since \(\langle h,r\rangle=\rho^2\), the vector
\(u_n-(\langle w_e,F_n\rangle)_e\) has zero sum and is therefore a
vector of cyclic offset differences; the references see none of this
field. The last term vanishes and the cost is \(\E\|\delta V\|_E^2\),
equal to the covariance trace for centred \(V\)
(supplementary section~\ref{sec:spatial}).

Put \(d=D'-D\). With the spatial coordinate first, the source
covariance difference is \(S(d)\otimes K\). In an orthonormal
eigenbasis of \(S(d)\), sum the diagonal temporal disturbance blocks
separately over its positive and negative eigenspaces. Denote the
positive sums at \(D,D'\) by \(A_+,B_+\) and the negative sums, in
reversed order, by \(A_-,B_-\). Let \(z_s\) be the summed transformed
readout variance at the model supplying \(A_s\) minus that at the model
supplying \(B_s\), on the same eigenspace. Equality of observation
covariances gives the matrix equations in \eqref{eq:temporal} with
\(t_s=p_s(d)\). At \(D,D'\) the selected increment variances sum to
\(Q_\ell(A_++B_-)\) and \(Q_\ell(A_-+B_+)\), respectively. Each sum is
at most the corresponding \(\tr\Cov(\delta_\ell V)\), hence at most
\(M\) for every \(\ell\in\mathcal J\).

Conversely, given feasible matrices, put
\[
 U_s=
 \begin{cases}
 (sS(d))_+/p_s(d),&p_s(d)>0,\\
 0,&p_s(d)=0 .
 \end{cases}
\]
Assign independent centred Gaussian disturbances with
respective covariances
\[
 U_+\otimes A_+ + U_-\otimes B_-,
 \qquad
 U_+\otimes B_+ + U_-\otimes A_- .
\]
Their costs obey \eqref{eq:temporal}, since each non-zero
\(U_s\) has trace one and a zero mass contributes nothing. For unknown
readout covariance, take centred Gaussian readout with transformed
within-frame covariances \(W_+\) and \((-W)_+\), respectively, where
\(W=z_+U_+-z_-U_-\), independently across frames and of all other terms.
The nuisance covariance at \(D\) minus that at \(D'\) is then
\[
 \sum_{s=\pm1}sU_s\otimes(A_s-B_s+z_sI_N)=S(d)\otimes K ,
\]
cancelling the source change.

For this readout apply \(L^{-1}\) and set the reference readout to zero.
Use \eqref{eq:realisation} for the disturbances. The reference readings
vanish, so the original joint Gaussian laws coincide by invertibility.
Under calibration, first match the noiseless laws with \(z_s=0\). Then add
to each model independent centred Gaussian readout with the full prescribed
edge and reference covariance \(\Sigma\) in each frame, independently
across frames.

Finally, if \(z_s=0\), testing at a maximiser of \(Q_\ell(K)\) yields
\(v_*t_s\le M\), and conversely \(A_s=t_sK\), \(B_s=0\) are feasible
whenever these inequalities hold. This proves \eqref{eq:exact}.
\end{proof}

The two directions of the proof rest on different facts. Necessity uses only
the equality of covariances that equal laws imply, so it covers disturbances
that are neither Gaussian nor centred. Equality of covariances alone does not
give equality of laws, and sufficiency is therefore established with centred
Gaussian models, whose laws are determined by their covariances. Calibration
enters only through the readout: it makes \(\Sigma\) common to both models,
which forces \(z_s=0\) in~\eqref{eq:temporal}, and it does not restrict the
offsets or the field.

At positive mismatch, \(\Ac\) is a bounded norm ball precisely when
\(v_*>0\). If \(v_*=0\), as for \(K=\one_N\one_N^\top\), then
\(\Ac=\R^k\). Without calibration, \(\Au\) is bounded precisely when
the compression of \(K\) to \(\one_N^\perp\) is non-scalar.
Otherwise \(\Au=\R^k\) (proposition~\ref{prop:closure} in
appendix~\ref{sec:closure}).
For \(K=I_N\), \(A_s=B_s=0\) and \(z_s=t_s\) admit all masses.
Supplementary section~\ref{sec:temporalexamples} gives a non-scalar
kernel with scalar compression. Brownian compression
is non-scalar since \(v_2>v_1\) on contrasts of equal norm. For Brownian
sources complete coverage is therefore necessary and sufficient for
identification throughout the model class.

Subtracting the calibrated readout covariance from the edge covariance at
a fixed frame leaves a diagonal source matrix plus a positive semidefinite
disturbance matrix. In the Frisch scheme, Ning et al.\ minimise the worst-case
mean-square error of a linear estimator over compatible covariance
decompositions~\cite[section~8]{Ning2015}. G'Sell, Shen-Orr and Tibshirani
use semidefinite programming to bound functionals over positive semidefinite
completions of a partially observed covariance matrix~\cite{GSell2014}.
Here the width is the supremum of the absolute differences in a rate
functional over pairs of admissible models with the same joint observation
law. The common law may vary between pairs. The temporal
constraints~\eqref{eq:temporal} couple the contributions of the two signs
across all tested increments.

\begin{example}[Equal-law witness]\label{ex:witness}
Take \(k=2\), \(\rho=0.6\), \(M=\Delta=1\), \(\tau=\Delta/2\) and \(N=3\), so
that \(v_1=5/3\), \(v_2=11/3\) and \(M/v_2=3/11\).
By~\eqref{eq:gmax}, \(g_{\max}=9\sqrt2/110\approx0.1157\). The rate vectors
\(D^-=(3/11,\,3/11+g_{\max})\approx(0.2727,0.3884)\) and
\(D^+=(3/11+g_{\max},\,3/11)\) have opposite rankings and equal totals, and
\(d=D^+-D^-=g_{\max}(1,-1)\). In the coordinates of \(E\), \(S(d)\) has
eigenvalues \(\pm M/v_2\), so \(p_+(d)=p_-(d)=M/v_2\) and \(d\) lies on the
boundary of \(\Ac\). The proof of theorem~\ref{thm:reduction} assigns the
transformed disturbance covariances \(S(d)_+\otimes K\) at \(D^-\) and
\((-S(d))_+\otimes K\) at \(D^+\). Before adding readout, the
\(2N\times2N\) covariance matrices of the labelled edge records are
\[
 \bigl[\diag(D^-)+L^{-1}S(d)_+L^{-*}\bigr]\otimes K
 \quad\text{and}\quad
 \bigl[\diag(D^+)+L^{-1}(-S(d))_+L^{-*}\bigr]\otimes K,
\]
which coincide because \(L^{-1}S(d)L^{-*}=\diag(d)\). The lag-two costs equal
\(M\) in both models and the lag-one costs equal \(v_1M/v_2=5M/11\). The field
is invisible to the references. Independent centred Gaussian readout
with the prescribed joint covariance may be added to each model.
The two joint laws are centred Gaussian with equal covariances and therefore
coincide.
\end{example}

The default case \emph{Opposite rankings} in the browser version of
\studio{} reproduces example~\ref{ex:witness}. The \emph{Equal-law witness}
view shows both edge covariance matrices before readout on a common scale,
their relative residual and the two increment costs. Supplementary
section~\ref{sec:repro} records the inputs, predictions and numerical checks.

\section{Sharp widths for totals and contrasts}\label{sec:widths}

Suppose \(\rho>0\). The region \(\mathcal T_a\) is convex and symmetric
under interchange
of coordinates; scaling each sign group by its own factor in \([0,1]\)
proves closure under coordinatewise decreases. The spectral splitting
\(S(d)=S(d)_+-(-S(d))_+\) gives the convex
masses \(p_s(d)=\tfrac12(\|S(d)\|_*+s\tr S(d))\). Thus
\(\mathcal A_a\) is convex, centrally symmetric and invariant under
edge permutations. Define
\begin{equation}\label{eq:scales}
 \alpha_a=\sup\{t\ge0:(t,0)\in\mathcal T_a\},
 \qquad
 \beta_a=\sup\{t\ge0:(t,t)\in\mathcal T_a\}.
\end{equation}
The scale \(\alpha_a\) governs changes concentrated in one sign group, and
\(\beta_a\) changes whose positive and negative masses are equal. Interchanging
the coordinates of a feasible pair and averaging gives
\begin{equation}\label{eq:sandwich}
 \{\Gamma<\beta_a\}\subseteq\mathcal A_a
 \subseteq
 \{d:\Gamma(d)\le\alpha_a,\ \|S(d)\|_*\le2\beta_a\},
\end{equation}
and \(\alpha_{\calib}=\beta_{\calib}=M/v_*\) whenever \(v_*>0\).
Let \(c_j\) have \(j\) entries equal to \(1\), \(j\) equal to \(-1\) and the rest
zero, where \(1\le j\le\lfloor k/2\rfloor\).

\begin{theorem}[Sharp widths]\label{thm:widths}
Suppose \(\rho>0\) and \(\alpha_a<\infty\).
With \(\theta=\rho^{-2}-1/k\),
\[
 \omega_a(\one)=\frac{\alpha_a}{1+\theta},
 \qquad
 \omega_a(c_j)=
 \frac{2j\beta_a}{j-1+\sqrt{1+2j\theta}} .
\]
For fixed \(k,K,M\) and \(c\), as \(\rho\downarrow0\),
\begin{equation}\label{eq:orders}
 \omega_a(\one)\sim\alpha_a\rho^2,\qquad
 \omega_a(c)\sim\beta_a\rho\|Pc\|_2
 \quad(Pc\ne0).
\end{equation}
Under calibration, every zero-sum contrast attains its
width at two rate vectors with equal totals.
\end{theorem}

\begin{proof}
Since \(L^*L=I_k+\theta\one\one^\top\), it follows that
\(\tr S(d)=(1+\theta)\one^\top d\).
The inequality \(|\tr S(d)|\le\Gamma(d)\) is an equality for
\(d\ge0\), and \eqref{eq:scales} yields the first formula.

For \(c_j\), average \(d\) over permutations within its positive and
negative groups, then average the result with its negative after
exchanging the groups and fixing the unused coordinates. Convexity and
symmetry preserve feasibility and the objective, leaving a multiple of
\(c_j\).

The active columns of \(L\) have Gram matrix
\(H_j=I_{2j}+\theta\one_{2j}\one_{2j}^\top\), so with
\(J_j=\diag(I_j,-I_j)\) the non-zero spectrum of
\(S(c_j)\) is that of \(J_jH_j\).
The within-group zero-sum subspaces give eigenvalues
\(1,-1\), each with multiplicity \(j-1\), and on the span of
\(\one_{2j},J_j\one_{2j}\) the remaining eigenvalues are
\(\pm\sqrt{1+2j\theta}\). Thus
\(p_+(ac_j)=p_-(ac_j)=|a|(j-1+\sqrt{1+2j\theta})\), and the second
formula follows from \eqref{eq:scales}.
For arbitrary \(d\), the off-diagonal block of \(S(d)\)
is \(Pd/\rho\); reflecting one component of \(E\) and applying the
nuclear norm triangle inequality establishes
\(2\|Pd\|_2/\rho\le\|S(d)\|_*\).
Put \(w=Pc\ne0\) and \(\bar c=\one^\top c/k\); testing multiples of
\(w\) and using \eqref{eq:sandwich} gives
\[
 \frac{\beta_a\|w\|_2^2}{\Gamma(w)}
 \le\omega_a(c)
 \le\beta_a\rho\|w\|_2+|\bar c|\omega_a(\one).
\]
Since \(\tr S(w)=0\) and
\[
 S(w)=
 \begin{pmatrix}
 0&w^\top/\rho\\
 w/\rho&P\diag(w)P
 \end{pmatrix},
\]
the triangle inequality yields
\(0\le\Gamma(w)-\|w\|_2/\rho
 \le\|P\diag(w)P\|_*/2\), which proves \eqref{eq:orders}.

Finally, \(S(\one)\succeq0\), so
\[
 2\Gamma(Pd)=\|S(Pd)\|_*
 \le\|S(d)\|_*+|\tr S(d)|=2\Gamma(d).
\]
For \(c\perp\one\), projection therefore preserves the objective and
calibrated feasibility; the calibrated ball is compact, and
Theorem~\ref{thm:reduction} realises its maximiser.
\end{proof}

The different orders in~\eqref{eq:orders} reflect the block structure of
\(S(d)\). Its scalar diagonal entry is \(\one^\top d/\rho^2\), whilst its off-diagonal block is
\(Pd/\rho\). Under the hypotheses of theorem~\ref{thm:widths}, the worst-case
width for the total is therefore of order \(\rho^2\). Equal-total changes
already give widths of order \(\rho\) for fixed non-zero contrasts. The
supplementary material gives non-asymptotic two-sided bounds for every
non-zero zero-sum contrast and shows that the first-order equivalence
in~\eqref{eq:orders} can fail when \(k\) grows (section~\ref{sec:contrasts}).

We now return to the Brownian pair of figure~\ref{fig:ranking}(a) and to the
threshold~\eqref{eq:gmax} of the introduction. For \(\rho>0\), the exchange
gives \(d=(-g,g)\) and \(\Gamma(d)=\sqrt{2}\,g/\rho\). Thus \eqref{eq:exact}
yields \(g_{\max}\) in~\eqref{eq:gmax}, and the difference width in
figure~\ref{fig:ranking}(b) is \(2g_{\max}\). For \(k=2\), theorem~\ref{thm:widths} gives
\(\wc(\one)=(M/v_2)\,2\rho^2/(2+\rho^2)\) and
\(\wc((1,-1))=(M/v_2)\sqrt2\,\rho\), the intercepts of the sections in
figure~\ref{fig:ranking}(b).

\section{Brownian sampling and reference design}\label{sec:brownian}

\subsection{Unknown readout covariance and three frames}

For \eqref{eq:brownian}, changing the exposure adds a multiple
of \(\one_N\one_N^\top-I_N/3\) to \(K\).
The constant component costs nothing in \eqref{eq:temporal}, whilst
\(z_s\) absorbs the identity component; an exact three-frame
calculation follows.

\begin{theorem}[Three Brownian frames]\label{thm:three}
For Brownian sampling, \(\Tu\) is independent of \(\tau\).
Put \(\mu=M/(8\Delta)\) and, by symmetry, order the
coordinates so that \(x=t_+/\mu\ge y=t_-/\mu\ge0\).
Every feasible pair satisfies
\begin{equation}\label{eq:polygon}
 x\le7,\qquad 3x+y\le24,\qquad x=7\ \Longrightarrow\ y=0 .
\end{equation}
For \(N=3\), these conditions are also sufficient.
Consequently,
\begin{equation}\label{eq:constants}
 \alpha_{\uncal}\le7\mu,\qquad
 \beta_{\uncal}\le6\mu,
\end{equation}
with both bounds attained for three frames.
\end{theorem}

\begin{proof}
For an exposure change \(\delta\), add
\((t_s\delta)_+\one_N\one_N^\top\) to \(A_s\) and
\((-t_s\delta)_+\one_N\one_N^\top\) to \(B_s\), and
replace \(z_s\) by \(z_s-t_s\delta/3\); every tested increment
annihilates \(\one_N\). The reverse change proves invariance, so
\(K^{(0)}\) suffices.

On the first three frames put \(u=f_3-f_1\) and \(v=2f_2-f_1-f_3\),
in terms of which the consecutive increments are \((u+v)/2,(u-v)/2\).
Then
\[
 Q_u(K^{(0)})=Q_v(K^{(0)})=4\Delta,\qquad
 u^\top K^{(0)}v=0,\qquad
 \|u\|^2=2,\quad\|v\|^2=6 .
\]
With \(a_s=Q_u(A_s)/M\), \(b_s=Q_v(B_s)/M\) and
\(x_s=t_s/\mu\), the lag-two and summed lag-one budgets give
\(a_s\le1\) and \(a_s+b_{-s}\le4\).
Applying \(3Q_u-Q_v\) to the matrix identity in
\eqref{eq:temporal} eliminates \(z_s\) and yields
\begin{equation}\label{eq:allocation}
 x_s\le3a_s+b_s\le3a_s+4-a_{-s}.
\end{equation}
Hence \(x_s\le7\) and
\(3x_s+x_{-s}\le16+8a_s\le24\).
If \(x_+=7\), equality in \eqref{eq:allocation} forces \(a_+=1\) and
\(a_-=0\). Thus \(Q_u(A_-)=0\), and \(Q_u(A_++B_-)\le M\) gives
\(Q_u(B_-)=0\). Positivity implies \(A_-u=B_-u=0\).
Multiplying the full negative-group equation by \(f_2^\top\) and \(u\)
then forces \(2\Delta t_-=0\), which proves
necessity.

For sufficiency take \(N=3\) and suppose
\eqref{eq:polygon} holds.
Choose
\[
 (a_+,b_+,a_-,b_-)=
 \begin{cases}
 (x/6,x/2,y/6,y/2),&x\le6,\\
 (1,x-3,(7-x)\lambda,3\lambda),&6<x\le7,
 \end{cases}
 \qquad
 \lambda=\frac{y}{24-3x}.
\]
These numbers satisfy
\(3a_s+b_s=x_s\), \(a_s\le1\) and
\(a_s+b_{-s}\le4\). For \(x_s>0\) both \(a_s,b_s\) are positive,
and for \(x_s=0\) both vanish. Here the last condition in
\eqref{eq:polygon} is essential.
For each active sign, set \(z_s=(4\Delta t_s-Ma_s)/2\) and
\(C_s=t_sK^{(0)}-z_sI_3\), so that \(Q_u(C_s)=Ma_s\),
\(Q_v(C_s)=-Mb_s\) and \(u^\top C_sv=0\).
Define
\[
 A_s^0=\frac{(C_su)(C_su)^\top}{Ma_s},
 \qquad
 B_s^0=\frac{(C_sv)(C_sv)^\top}{Mb_s}.
\]
The symmetric matrix \(C_s-A_s^0+B_s^0\) annihilates
\(u,v\), which span \(\one_3^\perp\), so it equals
\(\kappa_s\one_3\one_3^\top\). Adding its positive and negative parts
to \(A_s^0\) and \(B_s^0\), respectively, produces \(A_s,B_s\); all
variables of an inactive sign vanish.

The lag-two costs are \(Ma_s\) and the lag-one costs
\(M(a_s+b_{-s})/4\), so \eqref{eq:temporal} holds for the full records;
the pairs \((7\mu,0)\) and \((6\mu,6\mu)\) establish
\eqref{eq:constants}.
\end{proof}

The proof separates two kinds of information in the temporal records. The increment budget controls
the temporal contrasts \(u\) and \(v\) but not the common temporal level
\(\one_N\), and the conditions \(x\le7\) and \(3x+y\le24\) express what the
contrasts alone allow. They are derived from the restriction
of~\eqref{eq:temporal} to \(\one_N^\perp\), and for three frames they describe
the closure of the region. A solution of this compressed problem lifts to the
full records only if the cross-covariances between level and increments are
compatible, and this requirement produces the exceptional face \(x=7\).
There \(a_+=1\) and \(a_-=0\) together force \(A_-u=B_-u=0\), whilst
\(f_2^\top K^{(0)}u=2\Delta\ne0\). Saturation alone does not suffice,
as the allocation at \((6,6)\) has \(a_+=a_-=1\).
Proposition~\ref{prop:closure} in appendix~\ref{sec:closure} gives the
lifting condition for a general kernel and identifies the closure of \(\Tu\)
with the set of pairs admitting a compressed solution.

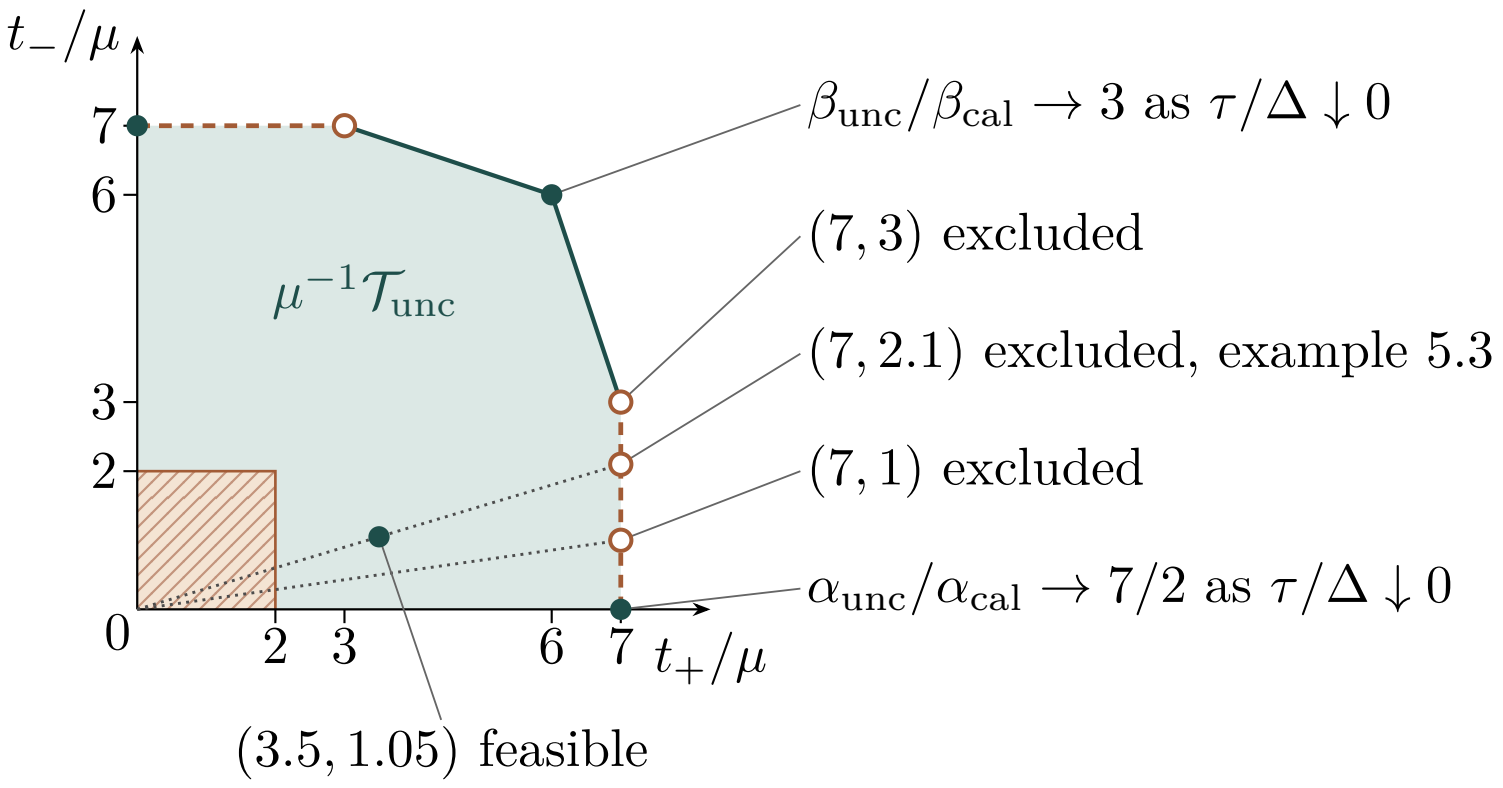
\begin{figure}[t]
\centering
\begin{tikzpicture}[x=13pt,y=13pt,font=\footnotesize,inner sep=1pt,
  axis/.style={-{Stealth[length=3.4pt]},line width=.42pt},
  lead/.style={line width=.35pt,black!60},
  edge/.style={slate,line width=.8pt},
  omit/.style={copper,line width=.9pt,dash pattern=on 2.4pt off 1.7pt}]
    \fill[tealtint] (0,0) -- (7,0) -- (7,3) -- (6,6) -- (3,7) -- (0,7) -- cycle;
    \fill[warmtint] (0,0) rectangle (2,2);
    \fill[pattern=north east lines,pattern color=copper!65] (0,0) rectangle (2,2);
    \draw[copper,line width=.5pt] (0,2) -- (2,2) -- (2,0);
    \draw[edge] (3,7) -- (6,6) -- (7,3);
    \draw[omit] (0,7) -- (3,7) (7,0) -- (7,3);
    \draw[axis] (0,0) -- (8.3,0) node[below=3pt] {\(t_+/\mu\)};
    \draw[axis] (0,0) -- (0,8.3) node[left=2pt] {\(t_-/\mu\)};
    \foreach \j in {2,3,6,7} {
      \draw (\j,0) -- ++(0,-.2) node[below] {\(\j\)};
      \draw (0,\j) -- ++(-.2,0) node[left] {\(\j\)};
    }
    \node[below left] at (0,0) {\(0\)};
    \node[slate] at (3.3,4.6) {\(\mu^{-1}\Tu\)};
    \draw[black!70,densely dotted,line width=.55pt] (0,0) -- (7,1);
    \draw[black!70,densely dotted,line width=.55pt] (0,0) -- (7,2.1);
    \draw[lead] (6,6) -- (9.6,7.3)
      node[right,black] {\(\beta_{\uncal}/\beta_{\calib}\to 3\) as \(\tau/\Delta\downarrow0\)};
    \draw[lead] (7,3) -- (9.6,5.4)
      node[right,black] {\((7,3)\) excluded};
    \draw[lead] (7,2.1) -- (9.6,3.7)
      node[right,black] {\((7,2.1)\) excluded, example~\ref{ex:presets}};
    \draw[lead] (7,1) -- (9.6,2.0)
      node[right,black] {\((7,1)\) excluded};
    \draw[lead] (7,0) -- (9.6,0.3)
      node[right,black] {\(\alpha_{\uncal}/\alpha_{\calib}\to 7/2\) as \(\tau/\Delta\downarrow0\)};
    \draw[lead] (3.5,1.05) -- (4.4,-1.6)
      node[below,black] {\((3.5,1.05)\) feasible};
    \foreach \point in {(0,7),(6,6),(7,0),(3.5,1.05)} \fill[slate] \point circle (2pt);
    \foreach \point in {(3,7),(7,3),(7,1),(7,2.1)}
      \filldraw[fill=white,draw=copper,line width=.75pt] \point circle (2pt);
\end{tikzpicture}
\caption{The three-frame region \(\mu^{-1}\Tu\) of theorem~\ref{thm:three},
with \(\mu=M/(8\Delta)\). In the non-negative quadrant its closure is cut
out by \(t_\pm\le7\mu\) and \(3t_\pm+t_\mp\le24\mu\). On each dashed
edge only the filled endpoint is feasible. Open markers are excluded
and filled markers feasible. The dotted segments show feasible strict
contractions of \((7,1)\) and \((7,2.1)\). The hatched square is the calibrated
region in the limit \(\tau/\Delta\downarrow0\).}
\label{fig:geometry}
\end{figure}

For \(N=3\) and \(\rho>0\), the larger spectral mass does not determine feasibility
(figure~\ref{fig:geometry}). In units of \(\mu\), \((7,0)\) is feasible
whereas \((7,1)\) is excluded, although \((7s,s)\) is feasible for
every \(0<s<1\). The missing boundary propagates to rate differences.
Since \(L\) is invertible,
\(S(1,-\varepsilon,0,\ldots,0)\) has one positive and one
negative eigenvalue for every \(\varepsilon>0\), and for sufficiently
small \(\varepsilon\) rescaling makes \(x=7\) and \(0<y<3\).
Every strict positive contraction is feasible, but the
original difference is not.
Thus \(\Au\) is non-closed for \(N=3\) and \(\rho>0\).
Pataki~\cite{Pataki2007} studies closedness of linear images of closed
convex cones. Here \(\Tu\) is a projection of an affine semidefinite
feasible set. Its missing boundary arises from the incompatibility of level
and increment covariances. The axial and diagonal scales are attained at
\((7\mu,0)\) and \((6\mu,6\mu)\), respectively. Example~\ref{ex:unattained}
exhibits a direction in which no feasible rate change attains the width.

For longer records the conditions~\eqref{eq:polygon} remain necessary,
since the argument uses only the first three frames. For \(N\ge4\),
overlapping triples force \(\alpha_{\uncal}<7\mu\) and
\(\beta_{\uncal}<6\mu\) (proposition~\ref{prop:four}).
The three-frame constants are therefore uniform in the frame count and
are attained exactly when \(N=3\).

\subsection{The value of calibration}

\begin{corollary}[Value of calibration]\label{cor:loss}
For Brownian sources, \(\rho>0\) and \(c\ne0\),
\[
 1\le\frac{v_2\beta_{\uncal}}M
 \le\frac{\wu(c)}{\wc(c)}
 \le\frac{v_2\alpha_{\uncal}}M
 \le\frac72\left(1-\frac{\tau}{6\Delta}\right).
\]
The two middle bounds are attained, as ratios of widths,
by \(c_j\) and \(\one\), respectively.
For \(N=3\),
\[
 \frac{\wu(\one)}{\wc(\one)}
 =\frac{7v_2}{8\Delta},
 \qquad
 \frac{\wu(c_j)}{\wc(c_j)}
 =\frac{3v_2}{4\Delta}.
\]
\end{corollary}

\begin{proof}
Apply \eqref{eq:sandwich} to the calibrated ball, noting that strict
and non-strict norm balls share their support function;
Theorem~\ref{thm:widths} supplies the extremal directions and
Theorem~\ref{thm:three} the constants.
\end{proof}

For three Brownian frames and \(\rho>0\), the ratios in
corollary~\ref{cor:loss} equal \((7/2)(1-\tau/(6\Delta))\) for the total and
\(3(1-\tau/(6\Delta))\) for balanced group contrasts, since
\(v_2=4\Delta(1-\tau/(6\Delta))\). As \(\tau/\Delta\) decreases to zero through
positive values, they approach \(7/2\) and \(3\), the limiting factors by which
calibration narrows these widths. For a zero-sum contrast whose groups have
different sizes the balanced factor can be exceeded (supplementary
section~\ref{sec:contrasts}). Calibration and exposure also interact. With
unknown readout covariance the temporal region does not depend on \(\tau\),
whereas under calibration every width scales with \(1/v_2\). Lengthening the
exposure from \(\tau=\Delta/2\) to \(\tau=\Delta\) lowers \(v_2\) from
\(11\Delta/3\) to \(10\Delta/3\). It therefore multiplies every non-zero
calibrated width by \(11/10\) and leaves every uncalibrated width unchanged.

\begin{example}[The excluded face]\label{ex:presets}
Take \(k=4\), \(\rho=M=\Delta=1\), \(\tau/\Delta=3/8\) and \(N=3\), so that
\(v_2=15/4\) and \(\mu^{-1}M/v_2=8\Delta/v_2=32/15\). Consider the rate change
\(d=(M/v_2)\tilde d\), with \(\tilde d=(63/32,-21/32,0,0)\) in units of
\(M/v_2\). Only two columns of \(L\) are active, and their Gram matrix is
\(I_2+\tfrac34\one_2\one_2^\top\), so the non-zero eigenvalues of
\(S(\tilde d)\) are those of
\(\diag(63/32,-21/32)(I_2+\tfrac34\one_2\one_2^\top)\), namely \(105/32\) and
\(-63/64\). Since the masses are positively homogeneous, the ordered temporal
coordinates of \(d\) are
\[
 (x,y)=\frac{8\Delta}{v_2}\bigl(p_+(\tilde d),p_-(\tilde d)\bigr)
 =\frac{32}{15}\Bigl(\frac{105}{32},\frac{63}{64}\Bigr)=(7,\,2.1).
\]
The two weak inequalities \(x\le7\) and \(3x+y=23.1\le24\) both hold, yet
\eqref{eq:polygon} excludes the pair because \(x=7\) and \(y>0\). Halving the
change gives \((3.5,1.05)\), which satisfies~\eqref{eq:polygon} and is
feasible. Hence the first change preserves no joint law with unknown readout
covariance, whereas the second does; neither preserves a law under calibration,
since \(\Gamma>M/v_2\) in both cases. The weak inequalities miss the exclusion
because they describe the closure of \(\Tu\): every point \((7s,2.1s)\) with
\(0<s<1\) is feasible, and only the limit point fails to lift.
\end{example}

The \emph{Excluded face} and \emph{Half contraction} presets in
\studio{} reproduce these decisions. For the feasible change the
\emph{Temporal feasibility} view reports the increment costs and residuals.
The exported record contains the matrices and scalars of a feasible
decomposition (supplementary section~\ref{sec:repro}).
Supplementary section~\ref{sec:sharp} analyses the distinct excluded
point \((7,1)\).

\subsection{Reference design}\label{sec:design}

Return to the reciprocal pair of section~\ref{sec:intro} and let the field live
in \(L^2(0,1)\). Take \(w_1(s)=1-s\), \(w_2(s)=s\) and
\(g_1(s)=1+0.1(2s-1)\), so that \(h=1\) and \(\rho^2=1/301\). These weights
arise as exit displacements of two reciprocal propagation paths driven by the
same field (supplementary section~\ref{sec:reciprocal}). In units of
\(M/v_2\), the calibrated widths of the total and the difference are \(2/603\)
and \(\sqrt{2/301}\). The ratio of the worst-case difference width to the
worst-case total width is approximately \(24.6\) under calibration and \(21.1\)
with three frames and unknown readout covariance.

A proposed reference with response \(g_{\rm add}\) changes the mismatch through
its component \(q_\perp=(I-\Pi_G)g_{\rm add}\) orthogonal to the existing
span. If \(q_\perp\ne0\), orthogonal projection gives
\begin{equation}\label{eq:new}
 \rho_{\rm new}^2=
 \rho^2-\frac{|\langle r,q_\perp\rangle|^2}
                 {\|q_\perp\|^2};
\end{equation}
if \(q_\perp=0\), the residual is unchanged. Complete coverage is obtained
precisely when \(r\in\spn\{q_\perp\}\). In the reciprocal example, adding the
tilt response \(g_{\rm add}(s)=2s-1\) gives \(h=g_1-0.1\,g_{\rm add}\). The
summed response then lies in the reference span, \(\rho_{\rm new}=0\), both
widths vanish, and both Brownian rates are identified. Adding instead
\(g_{\rm add}(s)=6s^2-6s+1\) leaves the mismatch unchanged. This non-zero
polynomial is orthogonal to both \(1\) and \(2s-1\), so it is linearly independent of \(g_1\)
but orthogonal to \(r\), and~\eqref{eq:new} gives \(\rho_{\rm new}=\rho\). The
reference dimension increases by one without changing any width. What matters
is alignment with the residual, not linear independence alone.

\section{Conclusion}\label{sec:conclusion}

For at least three Brownian frames, every admissible joint law identifies
every rate precisely when the references cover the summed field response. At positive
mismatch, some laws admit distinct rates whilst others identify them
uniquely. Two spectral masses and a temporal feasibility test characterise
the changes that can occur across the model class. For fixed dimension,
kernel and budget, the width for the total decreases quadratically as
\(\rho\downarrow0\), whilst the width for a fixed non-zero contrast decreases
linearly. A nearly determined total can therefore coexist with uncertainty
about the ranking.

For a general kernel, complete coverage identifies all rates unless the
readout is uncalibrated and \(K\) is proportional to \(I_N\).
At positive mismatch, finiteness of all calibrated widths is equivalent
to \(v_*>0\). Without calibration it is equivalent to non-scalar compression
of \(K\) to \(\one_N^\perp\). For three Brownian frames with \(\rho>0\)
and unknown readout covariance, the feasible set is convex but non-closed.
The two sharp three-frame bounds become strict from the fourth frame onwards.

The widths concern exact equality of laws. They quantify neither sampling
error nor stability under perturbations of the data. The budget tests
increments at lags one and two. The readout has constant covariance and is
uncorrelated across frames. Supplementary sections~\ref{sec:exposure}
and~\ref{sec:spatial} show how temporal readout correlations or
dependence among sources or between sources and offsets can defeat
identification. These counterexamples leave open the weakest sufficient
independence assumptions.

For reference design, equation~\eqref{eq:new} measures the reduction in
squared mismatch through the alignment of the new response component with
the residual \(r\). In the reciprocal example, \(2s-1\) completes coverage
and identifies both Brownian rates. The response \(6s^2-6s+1\) enlarges
the reference span but leaves every width unchanged.

\appendix
\section{Proof of proposition~\ref{prop:singleton}}\label{app:singleton}

Fix a unit vector \(w\in E\), a standard Gaussian variable
\(Z_0\) independent of the sources, and \(0<b\le M\).
Consider the transformed disturbance
\begin{equation}\label{eq:step}
 V_n=\sqrt b\,Z_0w\,\mathbf 1_{\{n\ge3\}} .
\end{equation}
Its tested increment costs are at most \(b\).
Use \eqref{eq:realisation}. Without calibration take zero readout.
Under calibration add independent centred Gaussian readout with the
prescribed joint covariance \(\Sigma\) of all edges and references in
each frame, independently across frames. In the chosen convention
denote the resulting recording law by \(Q_b\).

First take \(b=M\).
Suppose that another model at \(D'\) gives \(Q_M\).
Let \(C_1,C_2\) be its transformed disturbance covariance matrices for
the lag-one and lag-two increments beginning at frame one. Under
calibration cancel the common readout covariance contribution and put
\(R=0\). Without calibration let \(R\succeq0\) be the competitor's
within-frame covariance of \((\epsilon_n/\rho,P\eta_n)\). This matrix is
distinct from the residual \(R_n\). The remaining readout contribution
is \(2R\) at either lag. With the reversed difference \(S=S(D-D')\),
equality of the two increment covariances gives
\[
 v_1 S=C_1+2R,\qquad
 v_2 S+Mww^\top=C_2+2R .
\]
Since \(v_1>0\), the first equality implies \(S\succeq0\).
Subtracting gives
\[
 C_2=C_1+Mww^\top+(v_2-v_1)S .
\]
The budget requires \(\tr C_2\le M\).
As \(v_2-v_1=2\Delta>0\), taking traces forces
\(\tr C_1=\tr S=0\).
Positivity gives \(S=0\), and invertibility of \(L\)
gives \(D'=D\).

Now take \(0<b<M\). Choose a non-zero \(d\le0\) sufficiently small that
\(D'=D+d>0\) and \(v_2\tr S(-d)\le M-b\).
At \(D'\), retain \eqref{eq:step} and add an independent centred Gaussian
transformed disturbance with covariance \(S(-d)\otimes K\).
Since \(S(-d)\succeq0\), this restores exactly the removed source covariance.
The costs add and are at most \(b+(M-b)=M\) in every tested window.
Both fields are invisible to the references by \eqref{eq:realisation},
so the noiseless joint Gaussian laws coincide. Adding readout as above
gives \(Q_b\) at both strictly positive rate vectors.\qed

\section{Temporal compression and sharpness}\label{sec:closure}

Every tested increment annihilates the common temporal level.
We first characterise when a covariance decomposition on temporal
contrasts extends to the full record. We then use this criterion to
examine the sharpness of the Brownian bounds in
theorem~\ref{thm:three}.

Put
\[
 e=\one_N/\sqrt N,\qquad
 W=e^\perp,\qquad
 \Pi=I_N-ee^\top ,
\]
and write \(K_W=\Pi K\Pi|_W\).
For a temporal matrix \(C\), let \(C_W\) denote its
compression to \(W\).

Let \(\widehat{\mathcal T}\subseteq\R_+^2\) consist of the pairs
\((t_+,t_-)\) for which there exist matrices \(A_{s,W},B_{s,W}\)
and scalars \(z_s\in\R\) satisfying, for both signs,
\[
 A_{s,W}-B_{s,W}+z_sI_W=t_sK_W,
 \qquad A_{s,W},B_{s,W}\succeq0,
\]
together with the unchanged increment budgets for all \(\ell\in\mathcal J\),
\[
 Q_\ell(A_{s,W}+B_{-s,W})\le M .
\]
The variables now act on the \((N-1)\)-dimensional space \(W\).

\begin{proposition}\label{prop:closure}
A feasible compressed decomposition lifts to the full
temporal equations if and only if, for each sign,
\begin{equation}\label{eq:range}
 t_s\Pi Ke\in\ran(A_{s,W}+B_{s,W}).
\end{equation}
The closure of the uncalibrated temporal region satisfies
\[
 \overline{\Tu}=\widehat{\mathcal T}.
\]
For \(\rho>0\), the uncalibrated difference set is bounded
if and only if \(K_W\) is not a scalar multiple of \(I_W\).
For \(\rho>0\) and scalar \(K_W\), \(\Au=\R^k\).
\end{proposition}

\begin{proof}
Fix a sign \(s\), write \(A=A_{s,W}\), \(B=B_{s,W}\) and put
\(w=t_s\Pi Ke\). Use the decomposition \(\R^N=W\oplus\spn\{e\}\).
The off-diagonal blocks of the two lifts must differ by \(w\),
since the readout term has zero off-diagonal block.

A positive semidefinite block matrix
\[
 \begin{pmatrix}A&a\\a^\top&c\end{pmatrix}
\]
necessarily satisfies \(a\in\ran A\).
Every vector in \(\ker A\) must also annihilate
the off-diagonal block.
Consequently the difference of the two off-diagonal blocks
belongs to
\(\ran A+\ran B=\ran(A+B)\).
This proves necessity.

Conversely, suppose \(w=(A+B)x\).
Choose the off-diagonal blocks \(Ax\) and \(-Bx\).
The matrices
\[
 \begin{pmatrix}
 A&Ax\\x^\top A&x^\top Ax
 \end{pmatrix},
 \qquad
 \begin{pmatrix}
 B&-Bx\\-x^\top B&x^\top Bx
 \end{pmatrix}
\]
are positive semidefinite.
Increasing the appropriate lower-right entry makes their difference
\(t_s e^\top Ke-z_s\). This adjustment has zero increment cost, so the
two lifts satisfy the full matrix equation without changing either budget.

To prove closedness of \(\widehat{\mathcal T}\), observe that
the lag-one contrasts span \(W\).
Hence
\[
 H_0=\sum_{\ell\in\mathcal J}\ell\ell^\top
\]
is positive definite on \(W\).
Each compressed matrix \(C\) is a positive semidefinite summand in
one of the crossed budgets, so
\[
 \lambda_{\min}(H_0|_W)\tr C
 \le\tr(H_0C)\le|\mathcal J|M .
\]
The compressed matrices are therefore uniformly bounded. Along any
convergent sequence of mass pairs the equations also bound both \(z_s\).
Passing to a convergent subsequence of all the witnesses proves closedness.
Compression thus gives \(\overline{\Tu}\subseteq\widehat{\mathcal T}\).

Conversely, take any compressed feasible point and
\(0<\lambda<1\).
Scale all variables by \(\lambda\), then add
\(\varepsilon I_W\) to each compressed positive semidefinite
matrix, where \(0<4\varepsilon\le(1-\lambda)M\).
The equations are unchanged apart from scaling their
right-hand sides.
Since \(\|\ell\|^2=2\), the budgets remain valid.
The compressed matrices are now positive definite,
so \eqref{eq:range} holds.
Letting \(\lambda\uparrow1\) proves the closure identity.

Finally, if \(K_W\) is not scalar, its trace-free part is
non-zero. Taking trace-free parts in the compressed equations
and using the preceding matrix bounds gives a uniform bound
on each \(t_s\).
For \(\rho>0\) the norm \(\Gamma\) and the outer inclusion
in~\eqref{eq:sandwich} then bound
\(\Au\).

If \(K_W=\kappa I_W\), take
\(z_s=\kappa t_s\) and
\(A_{s,W}=B_{s,W}=\varepsilon I_W\)
with \(0<4\varepsilon\le M\).
This is feasible for arbitrary \(t_s\ge0\) and satisfies
\eqref{eq:range}.
Every pair lifts, proving \(\Au=\R^k\) for \(\rho>0\).
\end{proof}

For the Brownian results below set \(\mu=M/(8\Delta)\), as in
theorem~\ref{thm:three}. Two overlapping triples already exclude both
extremal pairs of the three-frame region.

\begin{proposition}\label{prop:four}
For every Brownian record with \(N\ge4\),
\[
 \alpha_{\uncal}<7\mu,\qquad
 \beta_{\uncal}<6\mu .
\]
\end{proposition}

\begin{proof}
By proposition~\ref{prop:closure}, it suffices to exclude both pairs
from \(\widehat{\mathcal T}\). Write \(A_s,B_s\) for the compressed
matrices and put \(x_i=f_{i+1}-f_i\) for \(i=1,2,3\).
Apply~\eqref{eq:allocation} to the overlapping windows
\((x_1,x_2)\) and \((x_2,x_3)\). The derivation uses only quadratic
forms on \(W\), so it applies to each compressed window.

In each window take \(u=x_i+x_{i+1}\) and \(v=x_i-x_{i+1}\).
For the axial endpoint \((7\mu,0)\), equality forces \(a_+=1\)
and \(b_+=4\). The first inequality in~\eqref{eq:allocation} discards
the non-negative terms \(3Q_u(B_+)/M\) and \(Q_v(A_+)/M\), which
must therefore vanish. For \(i=1,2\) this gives
\[
 Q_{x_i+x_{i+1}}(A_+)=M,\qquad
 Q_{x_i-x_{i+1}}(A_+)=0,
\]
and
\[
 Q_{x_i+x_{i+1}}(B_+)=0,\qquad
 Q_{x_i-x_{i+1}}(B_+)=4M.
\]
For the diagonal endpoint \((6\mu,6\mu)\), adding the two
sign inequalities forces both \(a_s=1\), both \(b_s=3\),
and the same zero quadratic forms.
Thus the preceding identities hold with \(4M\) replaced
by \(3M\).

Let \(b=4\) or \(3\), respectively.
Positivity gives
\[
 A_+^{1/2}x_1=A_+^{1/2}x_2=A_+^{1/2}x_3,
 \qquad
 B_+^{1/2}x_1=-B_+^{1/2}x_2=B_+^{1/2}x_3 .
\]
The squared norms of these vectors are \(M/4\) and \(bM/4\).
Hence
\[
 x_1^\top(A_+-B_+)x_3=(1-b)M/4\ne0 .
\]
On the other hand,
\(x_1^\top Kx_3=x_1^\top x_3=0\).
The compressed equation would therefore give
\(x_1^\top(A_+-B_+)x_3=0\), a contradiction.
Closedness of \(\widehat{\mathcal T}\) excludes convergence to either
endpoint, proving both strict inequalities.
\end{proof}

\begin{example}[An unattained directional width]\label{ex:unattained}
Return to three Brownian frames with unknown readout covariance.
Take \(k=2\), \(\rho=1\), and use the scalar coordinate
and the unit contrast \((1,-1)^\top/\sqrt2\).
In these coordinates
\[
 L=\begin{pmatrix}
 1&1\\1/\sqrt2&-1/\sqrt2
 \end{pmatrix}.
\]
Consider the difference
\[
 d_*=\mu
 \begin{pmatrix}
 2+\sqrt{15/2}\\2-\sqrt{15/2}
 \end{pmatrix}.
\]
Then
\[
 S(d_*)=\mu
 \begin{pmatrix}
 4&\sqrt{15}\\\sqrt{15}&2
 \end{pmatrix},
\]
whose eigenvalues are \(7\mu,-\mu\).
The normalised mass pair is \((7,1)\). By
theorems~\ref{thm:reduction} and~\ref{thm:three},
\(d_*\notin\Au\), whereas
\(\lambda d_*\in\Au\) for every \(0\le\lambda<1\).

Let
\[
 w=(\sqrt5,\sqrt3)^\top/\sqrt8,\qquad
 c_i=((L^*w)_i)^2 .
\]
Both entries of \(L^*w\) are non-zero, and
\(S(d_*)w=7\mu w\).
For every \(d\in\Au\),
\[
 c^\top d=w^\top S(d)w\le\Gamma(d)\le7\mu .
\]
Equality would require \(S(d)w=7\mu w\).
But the map
\[
 d\longmapsto S(d)w=L\diag(L^*w)d
\]
is invertible, so equality forces \(d=d_*\), which is
infeasible.
Central symmetry excludes attainment at \(-7\mu\) as well.
Nevertheless the feasible sequence \(\lambda d_*\),
\(\lambda\uparrow1\), gives
\[
 \wu(c)=7\mu .
\]
\end{example}

\section*{Data and code availability}
No empirical data were collected. The supplementary material contains the
analytical examples, the calculation engine and the numerical records for
the checks in supplementary section~\ref{sec:repro}.
\ifanonymous
\else
The code archive includes the browser version of
\href{https://shubhobratarudra.github.io/Diffusion_Attribution_studio/}%
{\emph{Diffusion Attribution Studio}} at revision \texttt{028aaf7},
distributed under the Boost Software License~1.0~\cite{StudioGitHub}.
The separate MATLAB release~1.0.2 on MATLAB Central File
Exchange~\cite{StudioFEX} was not used for these checks.
\fi

\section*{Acknowledgements}
\ifanonymous\else
\noindent\textbf{Funding.} This research received no specific funding.
\par\smallskip
\fi
\noindent\textbf{Competing interests.} The author declares no competing interests.
\par\smallskip
\noindent\textbf{Use of generative AI.}
Grammarly AI was used for language editing. All technical content,
mathematical derivations and numerical checks are the author's own
responsibility.

\clearpage
\setcounter{section}{0}
\setcounter{equation}{0}
\setcounter{table}{0}
\renewcommand{\thesection}{S\arabic{section}}
\renewcommand{\theequation}{S\arabic{equation}}
\renewcommand{\thetable}{S\arabic{table}}
\renewcommand{\theHsection}{S\arabic{section}}
\renewcommand{\theHequation}{S\arabic{equation}}
\renewcommand{\theHtable}{S\arabic{table}}
\numberwithin{equation}{section}
\renewcommand{\theequation}{S\arabic{equation}}
\renewcommand{\theHequation}{S\arabic{equation}}
\makeatletter
\@removefromreset{equation}{section}
\makeatother

\begin{center}
{\Large\bfseries Supplementary derivations\par}
\medskip
{\large Supplementary material for\par}
{\large\itshape Sharp identification bounds for diffusion rates\\
in cyclic relative measurements\par}
\ifanonymous\else
\medskip
{\normalsize Shubhobrata Rudra\par}
\fi
\end{center}

\medskip
\noindent\textbf{Description.} Ancillary derivations, further examples,
counterexamples under relaxed hypotheses and records of the software checks for the
identification of diffusion rates from cyclic relative measurements.

\medskip
\noindent
Notation follows the article. Numbers without the prefix S, such as
theorem~\ref{thm:reduction} or equation~\eqref{eq:budget}, refer to the
article. Unless stated otherwise, the sources are independent and the
disturbances are independent of the sources. The readout is independent of the
sources, offsets and field, with constant within-frame covariance and zero
cross-covariance between distinct frames. For Brownian sampling write
\[
 \nu=\frac{M}{v_2},\qquad
 \mu=\frac{M}{8\Delta},\qquad
 v_m=2(m\Delta-\tau/3).
\]
All covariance constructions below use centred Gaussian
variables unless otherwise specified.

\section{Exposure averaging and exact recovery}\label{sec:exposure}
\label{sec:budget}

For unit diffusion, the covariance of the underlying
positions at \(t,u\) is \(2\min(t,u)\).
The covariance function is bounded on the finite observation
interval, so Fubini's theorem applies to the exposure averages.

For \(i<j\), the assumption \(0<\tau\le\Delta\) gives
\[
 K_{ij}
 =\frac{2}{\tau^2}\int_0^\tau\int_0^\tau
       (i\Delta+s)\,dt\,ds
 =2i\Delta+\tau .
\]
On the diagonal,
\[
 K_{ii}
 =2i\Delta+
 \frac{2}{\tau^2}\int_0^\tau\int_0^\tau
       \min(s,t)\,ds\,dt
 =2i\Delta+\frac{2\tau}{3}.
\]
Consequently
\[
 K_{n+m,n+m}+K_{nn}-2K_{n,n+m}
 =2(m\Delta-\tau/3)=v_m .
\]

\paragraph{Exact recovery with complete coverage.}
Write \(\delta_mU_n=U_{n+m}-U_n\).
If \(r=0\), then
\[
 \Cov(\delta_mR_n,\delta_mY_{e,n})
 =D_ev_m+2\Cov(\epsilon_n,\eta_{e,n}).
\]
For \(1\le n\le N-2\),
\begin{equation}\label{eq:recovery}
 D_e=
 \frac{\Cov(\delta_2R_n,\delta_2Y_{e,n})
       -\Cov(\delta_1R_n,\delta_1Y_{e,n})}
      {2\Delta}.
\end{equation}
The readout contribution cancels because it is independent
of the lag. The exposure correction cancels because
\(v_2-v_1=2\Delta\).

For a general known non-zero kernel, put
\[
 C_e=\bigl(\Cov(R_i,Y_{e,j})\bigr)_{i,j=1}^N,\qquad
 K_0=K-\frac{\tr K}{N}I_N .
\]
At complete coverage \(C_e=D_eK+\kappa_eI_N\).
Thus, whenever \(K_0\ne0\),
\begin{equation}\label{eq:frobenius}
 D_e=\frac{\langle C_e,K_0\rangle_F}{\|K_0\|_F^2}.
\end{equation}

\paragraph{Example: a non-white stationary kernel.}
Let \(K_{ij}=b^{|i-j|}\), \(0<b<1\).
This is the covariance of the stationary Gaussian recursion
\[
 U_{n+1}=bU_n+\sqrt{1-b^2}\,\varepsilon_{n+1},
\]
with independent standard Gaussian innovations and
\(U_1\sim N(0,1)\) independent of them.
Here \(v_*=2(1-b^2)\), and complete coverage gives
\[
 D_e=\Cov(R_n,Y_{e,n+1})/b .
\]
The active hypothesis is temporal distinguishability of the
source and readout covariance shapes.

\paragraph{Counterexample: removal of temporal
distinguishability.}
Change only the kernel to \(K=I_N\).
Take two rate vectors \(D=(3,1)^\top\) and
\(D'=(1,3)^\top\).
At each edge use independent Gaussian readout with variance
\(4-D_e\) or \(4-D'_e\), respectively.
With zero field and offsets, both models have independent
\(N(0,4)\) edge readings.
The same independent reference readout may be added to both.

More generally, arbitrary non-negative \(D,D'\) are reconciled
by choosing \(m_e\ge\max\{D_e,D'_e\}\) and readout variances
\(m_e-D_e\), \(m_e-D'_e\).
Complete reference coverage therefore does not identify
temporally white sources without calibration.

\paragraph{Counterexample: removal of readout whiteness.}
Take again \(K_{ij}=b^{|i-j|}\), \(0<b<1\), the two positive
rate vectors above and complete coverage. With zero field, offsets
and reference readout, give the independent edge readout records
covariances \((4-D_e)K\) and \((4-D'_e)K\), respectively.
The within-frame covariances remain constant, but distinct frames
are now correlated. In each model the edge records are independent
with covariance \(4K\) each, so the joint Gaussian laws agree.
Thus \(K_0\ne0\) alone is insufficient when the unknown
readout can reproduce the source's temporal dependence.

\paragraph{Zero budget.}
The assumption \(M>0\) is essential for the necessity of complete reference
coverage. If \(M=0\), the lag-one constraints force \(F_n\) and \(Pu_n\) to be
constant in \(n\) almost surely. Since \(\one^\top u_n=\langle h,F_n\rangle\),
the full disturbance \(u_n\) is constant as well. Every Brownian rate is then
recovered directly from
\[
 D_e=
 \frac{\Var(\delta_2Y_{e,n})-\Var(\delta_1Y_{e,n})}
      {2\Delta},
\]
regardless of the reference span and without calibration. Removing strict
positivity of the budget alone therefore changes the global identification
criterion. The contrast between a law that saturates a positive budget and one
that does not is the subject of proposition~\ref{prop:singleton} of the
article.

\section{Spatial realisation and the role of independence}\label{sec:spatial}

For \(\rho>0\), consider an arbitrary square-integrable
process \(V_n=(a_n,b_n)\in\R\oplus\one^\perp\).
Set
\begin{equation}\label{eq:lift}
 F_n=a_nr/\rho,\qquad
 u_n=b_n+\rho a_n\one/k .
\end{equation}
Then
\[
 \sum_e\bigl(u_{e,n}-\langle w_e,F_n\rangle\bigr)
 =\rho a_n-\frac{a_n}{\rho}\langle h,r\rangle=0 .
\]
Taking \(p_{1,n}=0\) and defining successively
\[
 p_{e+1,n}=p_{e,n}+u_{e,n}-\langle w_e,F_n\rangle
\]
gives \(p_{k+1,n}=p_{1,n}\).
All these variables are square-integrable, since the
construction uses bounded linear maps.

These choices give
\[
 \langle g_j,F_n\rangle=0,\qquad Pu_n=b_n,
\]
and, for every temporal contrast \(\ell\),
\begin{equation}\label{eq:cost}
 \|\delta_\ell F\|_H^2+\|P\delta_\ell u\|_2^2
 =\|\delta_\ell V\|_E^2 .
\end{equation}
Thus every such \(V\) is realised at its own increment cost.

The same argument applies whenever the offset map has range
\(\one^\perp\): choose a linear right inverse on this
finite-dimensional range.

\paragraph{Example: fluctuating reference records.}
Suppose \(G\ne\{0\}\) and fix \(0<b<M\).
Construct a common-law pair using budget \(M-b\), with
\eqref{eq:lift} if \(\rho>0\) and zero field and offsets
if \(\rho=0\), as in theorem~\ref{thm:reduction}.
For a unit \(g\in G\), add
\(F_n^{\rm ref}=T_ng\), where the \(T_n\) are independent
\(N(0,b/2)\) variables independent of the construction.
Then \(\E|\delta_\ell T|^2=b\) for every tested \(\ell\).

Additional offset differences can cancel
\(P(\langle w_e,F_n^{\rm ref}\rangle)_e\).
This leaves \(V\) unchanged when \(\rho>0\) and adds an independent term of
the same law to \((Y,Z)\) in both models. At least one reference
fluctuates since some \(\langle g_j,g\rangle\ne0\).
The two field components are orthogonal at every increment,
so their costs add. Hence every difference admissible with
budget \(M-b\) persists with non-constant references.

\paragraph{Counterexample: dependence between sources
and offsets.}
Allowing unrestricted dependence between offsets and sources
can defeat identification even with complete coverage.
Take \(k=2\), \(F=0\) and
\[
 D^+=\nu(3/2,1/2)^\top,\qquad
 D^-=\nu(1/2,3/2)^\top .
\]
Retain independent Brownian sources but allow
\(u_n=-PX_n\).
This is a cyclic offset difference and satisfies
\[
 \E\|P\delta_m u_n\|^2
 =v_m\tr\bigl(P\diag(D^\pm)P\bigr)
 =\nu v_m\le M .
\]
The noiseless readings are now
\[
 Y_n=(I-P)X_n=\tfrac12\one\one^\top X_n .
\]
Their law depends only on the common total \(2\nu\).
The source rankings are opposite.
Only independence between the offsets and the sources has
been removed.

\paragraph{Counterexample: dependence between sources.}
Retain disturbance independence and complete coverage,
but allow correlated Gaussian sources.
Let \(k=3\),
\[
 v=(1,1,-2)^\top/\sqrt6,\qquad
 D=\nu(2,1,7/4)^\top .
\]
In the first model use source covariance
\(\diag(D)\otimes K\) and independent offset disturbance
covariance \(\nu vv^\top\otimes K\).
Since \(v\perp\one\), this disturbance is cyclic and its
largest increment cost is \(\nu v_2=M\).

In the second model use zero disturbance and source covariance
\[
 [\diag(D)+\nu vv^\top]\otimes K .
\]
The full recording covariances coincide.
The second marginal rate vector is
\[
 D'=D+\nu(1/6,1/6,2/3)^\top .
\]
In particular \(D_1>D_3\), whereas \(D'_1<D'_3\).
Thus allowing cross-source covariance alone destroys the
complete-coverage identification result.

\section{Examples of temporal compression}\label{sec:temporalexamples}

Use the notation of appendix~\ref{sec:closure} of the article.
Write \(e=\one_N/\sqrt N\), \(W=e^\perp\), \(\Pi=I_N-ee^\top\) and
\(K_W=\Pi K\Pi|_W\). At positive mismatch, boundedness under unknown
readout depends on the compression \(K_W\) (proposition~\ref{prop:closure}).

\paragraph{A rank-one perturbation.}
For \(N\ge3\), choose a unit \(w\in W\) and consider
\[
 K_\varepsilon
 =I_N+ee^\top+\tfrac12(ew^\top+we^\top)
      +\varepsilon ww^\top,\qquad \varepsilon\ge0 .
\]
On \(\spn\{e,w\}\) the matrix is represented by
\[
 \begin{pmatrix}2&1/2\\1/2&1+\varepsilon\end{pmatrix},
\]
and on its orthogonal complement it is the identity.
Thus every \(K_\varepsilon\) is positive definite and
non-scalar.

For \(\varepsilon>0\), the compression
\(I_W+\varepsilon ww^\top\) is non-scalar, so the
uncalibrated difference set is bounded.

At \(\varepsilon=0\), the compression is the identity.
The full covariance remains non-scalar, yet
\(\Au=\R^k\) whenever \(\rho>0\).
By contrast, complete reference coverage identifies every
rate for all \(\varepsilon\ge0\).
The distinction is between temporal information in the full
records and temporal information controlled by the increment
budget.

\paragraph{Counterexample: two Brownian frames.}
Outside the standing assumption \(N\ge3\), take \(N=2\)
with only the available lag-one budget. Then
\(W\) is one-dimensional.
Every compression \(K_W\) is scalar.
Consequently \(\Au=\R^k\) for every \(\rho>0\), even though
the Brownian kernel itself is non-scalar.
Thus three frames are necessary for a finite uniform
uncalibrated bound under incomplete coverage.

\section{Extremal allocations and an excluded boundary}\label{sec:sharp}

For three Brownian frames and \(\rho>0\), use the normalisation
\[
 x=\frac{\max\{p_+,p_-\}}{\mu},\qquad
 y=\frac{\min\{p_+,p_-\}}{\mu}.
\]
Here \(x\ge y\ge0\). The temporal conditions~\eqref{eq:polygon} of
theorem~\ref{thm:three} are
\[
 x\le7,\qquad 3x+y\le24,\qquad
 x=7\Longrightarrow y=0 .
\]

\paragraph{The two extremal allocations.}
Label the larger mass by \(+\).
For \((x,y)=(7,0)\), the construction in the proof of
theorem~\ref{thm:three} gives
\[
 (a_+,b_+,a_-,b_-)=(1,4,0,0).
\]
The positive-group disturbance consumes the full lag-two
budget in one model and the full lag-one budget in the other.

For \((x,y)=(6,6)\), the allocation is
\[
 (a_+,b_+,a_-,b_-)=(1,3,1,3).
\]
Both models exhaust both budgets.
These allocations establish the distinct sharp constants
\(7\mu\) and \(6\mu\).

The pair \((13/2,13/2)\) satisfies the separate spectral
bounds \(x,y\le7\), but violates \(3x+y\le24\).
Thus separate control of the two signs is insufficient.
Conversely, \((15/2,0)\) satisfies the weighted inequality
but violates \(x\le7\).
Neither inequality can be discarded.

\paragraph{A boundary point compatible only after compression.}
For \((x,y)=(7,1)\), the formal allocation is
\[
 (a_+,b_+,a_-,b_-)=(1,4,0,1).
\]
It satisfies both scalar budget inequalities.
In the contrast space spanned by
\(u=f_3-f_1\) and \(v=2f_2-f_1-f_3\), the compressed
decomposition can be obtained by placing the two non-negative
quadratic masses on the respective orthogonal directions:
\[
 A_{s,W}=\frac{Ma_s}{4}uu^\top,\qquad
 B_{s,W}=\frac{Mb_s}{36}vv^\top .
\]
At \(K^{(0)}\) the identities follow from
\(\|u\|^2=2\), \(\|v\|^2=6\) and the choice of \(z_s\)
in the proof of theorem~\ref{thm:three}. For exposure \(\tau\),
replace \(z_s\) by \(z_s-t_s\tau/3\).

For the negative group, however, both matrices annihilate
\(u\). The full equation would therefore require
\[
 0=t_-f_2^\top K^{(0)}u=2\Delta t_->0,
\]
a contradiction.
The single missing requirement is compatibility of the
level--increment cross-covariances.
This gives a concrete failure of the range condition
\eqref{eq:range}.

Example~\ref{ex:unattained} of the article realises these spectral
masses as the limit of an admissible sequence of rate changes.
Proposition~\ref{prop:four} explains the strict bounds for four or more frames.

\section{Reciprocal paths and reversal of a ranking}\label{sec:reciprocal}

Consider the two boundary-value responses obtained by solving
\[
 u''(s)=f(s),\qquad u''(s)=f(1-s),
 \qquad u(0)=u'(0)=0
\]
in the respective propagation coordinates.
For \(f\in L^2(0,1)\), integration gives the exit
displacements
\[
 \int_0^1(1-s)f(s)\,ds,\qquad
 \int_0^1s f(s)\,ds .
\]
Thus \(w_1(s)=1-s\), \(w_2(s)=s\) and \(h=1\).

Let \(g(s)=1+\varepsilon(2s-1)\).
Since \(\langle h,g\rangle=1\) and
\(\|g\|^2=1+\varepsilon^2/3\),
\begin{equation}\label{eq:rho}
 \rho^2=\frac{\varepsilon^2}{3+\varepsilon^2}.
\end{equation}
For \(\varepsilon=0.1\), one obtains \(\rho^2=1/301\).
Take Brownian sampling for the following widths and construction.
Theorem~\ref{thm:widths} gives
\[
 \wc(\one)=\nu\,\frac{2}{603},
 \qquad
 \wc((1,-1)^\top)=\nu\sqrt{\frac{2}{301}} .
\]
Consequently
\[
 \frac{\wc((1,-1)^\top)}{\wc(\one)}
 =\frac{603}{\sqrt{602}}\simeq24.5764.
\]
For three frames, the exact uncalibrated ratio is
\[
 \frac{\wu((1,-1)^\top)}{\wu(\one)}
 =\frac67\,\frac{603}{\sqrt{602}}
 \simeq21.0655.
\]
The effect of an additional reference on this example, including the
informative tilt \(2s-1\) and the uninformative quadratic \(6s^2-6s+1\), is
treated in section~\ref{sec:design} of the article.

\paragraph{Explicit opposite rankings at fixed total.}
For any \(\rho>0\), put
\[
 a=\frac{\nu\rho}{\sqrt2},\qquad
 D^\pm=D_0\one\pm\frac a2(1,-1)^\top,
 \qquad D_0>a/2.
\]
Both models have strictly positive rates and common total
\(2D_0\).
In the scalar and unit-contrast coordinates of \(E\),
\[
 S(D^+-D^-)=\nu
 \begin{pmatrix}0&1\\1&0\end{pmatrix}.
\]
Let \(v_\pm=(1,\pm1)^\top/\sqrt2\).
Assign transformed disturbance covariances
\[
 \Cov(V^-)=\nu v_+v_+^\top\otimes K,\qquad
 \Cov(V^+)=\nu v_-v_-^\top\otimes K .
\]
Each disturbance has maximal increment cost \(M\).
Their covariance difference cancels the source change
because
\[
 v_+v_+^\top-v_-v_-^\top
 =\begin{pmatrix}0&1\\1&0\end{pmatrix}.
\]
The spatial construction \eqref{eq:lift} produces identical
joint recording laws, although
\[
 D_1^+-D_2^+=a,\qquad D_1^--D_2^-=-a .
\]
The calibrated difference width \(2a=\sqrt2\,\nu\rho\) is attained.

\section{Exact two-source geometry}\label{sec:two}

For \(k=2\) and Brownian sampling, let \(d=D^+-D^-\) and introduce
\[
 s=\frac{d_1+d_2}{\nu},\qquad
 t=\frac{d_1-d_2}{\nu}.
\]
For \(\rho>0\), in scalar and unit-contrast coordinates,
\[
 B=\nu^{-1}S(d)=
 \begin{pmatrix}
 s/\rho^2&t/(\sqrt2\rho)\\
 t/(\sqrt2\rho)&s/2
 \end{pmatrix}.
\]
A symmetric \(2\times2\) matrix has positive and negative
spectral masses at most one if and only if
\begin{equation}\label{eq:twotests}
 |\tr B|\le1,\qquad -I_2\preceq B\preceq I_2 .
\end{equation}
For eigenvalues of the same sign the trace controls their
combined magnitude; for opposite signs the matrix
inequalities control their individual magnitudes.

The trace condition gives
\[
 |s|\le w_\Sigma,\qquad
 w_\Sigma=\frac{2\rho^2}{2+\rho^2}.
\]
This ensures non-negative diagonal entries of \(I_2\pm B\).
Their determinant conditions are
\[
 t^2\le(\rho^2+s)(2+s),\qquad
 t^2\le(\rho^2-s)(2-s).
\]
Taking the smaller right-hand side yields the exact
calibrated section
\begin{equation}\label{eq:slice}
 \boxed{
 |s|\le\frac{2\rho^2}{2+\rho^2},\qquad
 |t|\le\sqrt{(\rho^2-|s|)(2-|s|)} .
 }
\end{equation}
At \(s=0\) the endpoints are
\(t=\pm\sqrt2\,\rho\).
At \(|s|=w_\Sigma\), the boundary segment is
\(-w_\Sigma\le t\le w_\Sigma\).
At \(\rho=0\) the section consists only of the origin.
Figure~\ref{fig:ranking}(b) of the article draws~\eqref{eq:slice} for
\(\rho=0.6\) and \(\rho=0.25\).

\paragraph{Why both spectral tests are necessary.}
Take \(\rho=1\).
At \((s,t)=(0,\sqrt2)\), the eigenvalues of \(B\) are
\(1,-1\), so the point is feasible and lies on the boundary.

At \((s,t)=(1,0)\),
\[
 B=\diag(1,1/2).
\]
Its operator norm is one, but its positive spectral mass
is \(3/2\).
Thus the operator-norm condition alone is insufficient.

Conversely, at \((s,t)=(0,2)\), the trace vanishes,
but the eigenvalues are \(\pm\sqrt2\).
Thus the trace condition alone is insufficient.

\paragraph{Explicit realisation of every feasible point.}
At \(\rho=0\) take identical models. For \(\rho>0\), let
\[
 J_\rho=L^{-1}=
 \begin{pmatrix}
 \rho/2&1/\sqrt2\\
 \rho/2&-1/\sqrt2
 \end{pmatrix},
\]
and choose
\[
 D^\pm=(\nu+\|d\|_\infty/2)\one\pm d/2 .
\]
Both vectors have strictly positive entries.

Take a field invisible to the references and transformed
disturbance covariances \(\nu B_+\otimes K\) at \(D^-\)
and \(\nu(-B)_+\otimes K\) at \(D^+\).
With zero readout, the original edge covariance matrices
are
\[
 \begin{aligned}
 \Sigma^-&=
 [\diag(D^-)+\nu J_\rho B_+J_\rho^\top]\otimes K,\\
 \Sigma^+&=
 [\diag(D^+)+\nu J_\rho(-B)_+J_\rho^\top]\otimes K .
 \end{aligned}
\]
They coincide because
\[
 \nu J_\rho BJ_\rho^\top=\diag(d).
\]
The lag-two costs are
\(M\tr B_+\) and \(M\tr(-B)_+\).
Both costs are at most \(M\) if and only if \eqref{eq:slice} holds.
Their maximum equals \(M\) on its boundary.

Outside the region the covariance cancellation still holds
algebraically, but at least one budget is exceeded.
Theorem~\ref{thm:reduction} excludes every alternative admissible
calibrated realisation there.

A common independent readout with any prescribed joint
covariance may be added to the two constructions.

\section{Contrasts, equal totals and dimension dependence}\label{sec:contrasts}

Assume \(\rho>0\) and \(\alpha_a<\infty\) for the convention under
consideration. The projection argument in the proof of
theorem~\ref{thm:widths} gives the calibrated identity
for Brownian sampling (replace \(\nu\) by \(M/v_*\) for general
\(K\) with \(v_*>0\))
\[
 \wc(c)=
 \max_{\substack{\one^\top d=0\\
                  \Gamma(d)\le\nu}}c^\top d
 \qquad(c\perp\one).
\]
For a balanced group contrast \(c_j\), symmetry gives the
same equal-total reduction under either readout convention,
with the corresponding supremum if attainment is not known.
The reduction need not extend to arbitrary zero-sum
contrasts without calibration.

\paragraph{Example: a balanced contrast.}
For even \(k\) and \(j=k/2\),
\[
 \omega_a(c_{k/2})
 =\frac{k\beta_a}{k/2-1+\sqrt k/\rho}.
\]
Both groups have the same cardinality.
Interchanging them and reversing the rate change preserves
the objective and removes the total component.

\paragraph{Counterexample: an unbalanced zero-sum contrast.}
Take three Brownian frames, \(k=16\), \(\rho=1\), and
\[
 c=(15,-1,\ldots,-1)^\top .
\]
The coefficients sum to zero, but the two groups have
different cardinalities.

Average over permutations of the last fifteen coordinates.
For the equal-total problem, every resulting vector is a
multiple of \(c\).
On the span of the scalar coordinate and the unit vector
\(c/\|c\|_2\), the matrix \(S(c)\) is
\[
 \begin{pmatrix}
 0&4\sqrt{15}\\
 4\sqrt{15}&14
 \end{pmatrix}.
\]
Its eigenvalues are \(24,-10\), with fourteen additional
eigenvalues equal to \(-1\).
Thus \(p_+(c)=p_-(c)=24\), while \(\|c\|_2^2=240\).

It follows that
\[
 \wc(c)=10\nu,\qquad
 \sup_{\substack{d\in\Au\\\one^\top d=0}}c^\top d
 =\frac{6\mu}{24}\,240=60\mu .
\]

Consider instead
\[
 d_0=\frac{\mu}{4}\left(c+\frac25\one\right).
\]
The two-dimensional block of \(S(d_0)/\mu\) is
\[
 \begin{pmatrix}
 8/5&\sqrt{15}\\
 \sqrt{15}&18/5
 \end{pmatrix},
\]
with eigenvalues \(33/5,-7/5\).
The remaining fourteen eigenvalues are \(-3/20\).
Consequently its normalised spectral masses are
\[
 x=\frac{33}{5},\qquad y=\frac72 .
\]
They satisfy
\[
 x<7,\qquad 3x+y=\frac{233}{10}<24 .
\]
The difference \(d_0\) is therefore strictly feasible,
and \(c^\top d_0=60\mu\).
A sufficiently small positive enlargement of \(d_0\)
remains feasible and increases the objective.
Hence
\begin{equation}\label{eq:unbalanced}
 \wu(c)>60\mu
 =\sup_{\substack{d\in\Au\\\one^\top d=0}}c^\top d .
\end{equation}
In particular,
\[
 \frac{\wu(c)}{\wc(c)}
 >\frac{3v_2}{4\Delta}.
\]
Thus the sharp balanced-group factor cannot be asserted
for every zero-sum contrast.
The active hypothesis is the exchange symmetry of the
two groups, not merely the zero sum of their coefficients.

\paragraph{Quantitative contrast asymptotics.}
For every \(c\perp\one\), \(c\ne0\), the proof of
theorem~\ref{thm:widths} gives
\[
 \frac{\beta_a\|c\|_2^2}{\Gamma(c)}
 \le\omega_a(c)\le\beta_a\rho\|c\|_2 .
\]
Since \(P\) is an orthogonal projection,
\[
 \|P\diag(c)P\|_*\le\|\diag(c)\|_*=\|c\|_1 .
\]
Consequently
\begin{equation}\label{eq:quantitative}
 \frac{\beta_a\rho\|c\|_2}
      {1+\rho\|c\|_1/(2\|c\|_2)}
 \le\omega_a(c)
 \le\beta_a\rho\|c\|_2 .
\end{equation}
For fixed \(k\), the two bounds agree to first order
uniformly over non-zero zero-sum contrasts, because
\(\|c\|_1\le\sqrt k\|c\|_2\).

\paragraph{Counterexample: increasing dimension.}
For the balanced contrast with even \(k\),
\[
 \frac{\omega_a(c_{k/2})}
      {\beta_a\rho\|c_{k/2}\|_2}
 =
 \frac{1}{1+(1/2-1/k)\rho\sqrt k}.
\]
At fixed \(k\), this ratio tends to one as
\(\rho\downarrow0\).
If instead \(k\to\infty\) through even integers and
\(\rho=k^{-1/2}\), then \(\rho\downarrow0\) but the ratio
tends to \(2/3\).
The fixed-dimension assumption cannot therefore be removed
from the first-order equivalence without controlling
\(\rho\sqrt k\).

\section{Reproducibility of the worked examples}\label{sec:repro}

The calculation engine of \studio{} evaluates the closed-form expressions
and Gaussian constructions in examples~\ref{ex:witness} and
\ref{ex:presets} and the reference design in section~\ref{sec:design}
of the article. The accompanying code archive contains the engine,
the verification script \texttt{check.cjs} and its numerical output.
Running \texttt{node check.cjs} with Node.js~24.24.0 reproduces the
checks below, including all five cases in table~\ref{tab:checks}.
All 28 built-in regression checks passed.
\ifanonymous
\else
The calculation engine is the first script in the browser file at
repository revision
\texttt{028aaf78\allowbreak04cf4e88\allowbreak21a50ed0\allowbreak6ce191fe\allowbreak28098ce2}.
The separate MATLAB implementation~\cite{StudioFEX} was not executed.
\fi

\paragraph{Two-source checks.} The default case `Opposite rankings' has \(k=2\),
\(\rho=0.6\), \(M=\Delta=1\), \(\tau/\Delta=1/2\) and \(N=3\), with the
difference coordinate at its intercept and the total coordinate zero. The
article predicts \(d=(9\sqrt2/110)(1,-1)\approx0.115708382\,(1,-1)\), a point on the
boundary of \(\Ac\) (\(\Gamma=M/v_2\)), lag-one and lag-two costs \(5M/11\) and
\(M\), and equal covariance matrices. The engine returned
\(d=0.11570838237598052\,(1,-1)\), the status `boundary' with gauge \(1\), costs
\(0.45454545\) and \(1\), and a relative Frobenius covariance residual of
\(3.9\times10^{-16}\). For the preset `Reciprocal paths', \(\rho=1/\sqrt{301}\),
the predicted widths in units of \(M/v_2\) are \(2/603=3.3167496\times10^{-3}\)
for the total and \(\sqrt{2/301}=8.1513915\times10^{-2}\) for the difference;
the engine returned \(3.3167495854063\times10^{-3}\) and
\(8.1513914593922\times10^{-2}\).

\paragraph{Three-frame checks.} Table~\ref{tab:checks} lists the five temporal
presets. All use \(k=4\), \(\rho=M=\Delta=1\), \(\tau/\Delta=3/8\) and \(N=3\),
so that \((x,y)=(32/15)(p_+(\tilde d),p_-(\tilde d))\). The observed spectral
masses equal the predicted rationals to every printed digit, for instance
\(3.28125\) and \(0.984375\) in the first row.

\begin{table}[ht]
\centering
\small
\renewcommand{\arraystretch}{1.45}
\caption{Temporal presets of the browser engine. The rate change \(\tilde d\) is
in units of \(M/v_2\); \((x,y)\) is in units of \(\mu=M/(8\Delta)\). An
asterisk marks a feasible change for which the engine also constructed a
temporal witness that passed its diagnostics.}
\label{tab:checks}
\begin{tabular}{@{}>{\raggedright\arraybackslash}p{0.17\linewidth}
>{\raggedright\arraybackslash}p{0.20\linewidth}
>{\raggedright\arraybackslash}p{0.16\linewidth}
>{\raggedright\arraybackslash}p{0.19\linewidth}
>{\raggedright\arraybackslash}p{0.17\linewidth}@{}}
\toprule
Preset & \(\tilde d\) & Predicted \((p_+,p_-)\) & Predicted \((x,y)\), verdict
& Observed \((x,y)\), verdict\\
\midrule
Excluded face & \((\tfrac{63}{32},-\tfrac{21}{32},0,0)\) &
\((\tfrac{105}{32},\tfrac{63}{64})\) & \((7,2.1)\), excluded &
\((7,2.1)\), excluded\\
Half contraction & \((\tfrac{63}{64},-\tfrac{21}{64},0,0)\) &
\((\tfrac{105}{64},\tfrac{63}{128})\) & \((3.5,1.05)\), feasible &
\((3.5,1.05)\), feasible\(^*\)\\
Axial limit & \((\tfrac{15}{8},0,0,0)\) & \((\tfrac{105}{32},0)\) &
\((7,0)\), feasible & \((7,0)\), feasible\(^*\)\\
Balanced limit & \(\tfrac{15}{16}(1,1,-1,-1)\) &
\((\tfrac{45}{16},\tfrac{45}{16})\) & \((6,6)\), feasible &
\((6,6)\), feasible\(^*\)\\
Shared-budget exclusion & \((1,1,-1,-1)\) & \((3,3)\) &
\((6.4,6.4)\), excluded since \(3x+y>24\) & \((6.4,6.4)\), excluded\\
\bottomrule
\end{tabular}
\end{table}

\paragraph{Tolerances and exact decisions.}
For a scaled change \(\tilde d\), the engine reports the gauge \(\Gamma\), which
is at most \(1\) exactly when \(d\in\Ac\), together with the tolerance
\(64k\varepsilon\max\{1,|\Gamma|\}\). Here \(k\) is the number of sources and
\(\varepsilon=2^{-52}\). The verdicts at the cuts \(\Gamma=1\), \(x=7\) and
\(3x+y=24\) follow a different rule. Where an exact sign is available it is
used. Otherwise the two compared quantities \(a\) and \(b\) are compared in
floating point with the tolerance \(64k\varepsilon\max\{1,|a|,|b|\}\), and a
difference inside this tolerance is reported as undecided (`near'). The exact
sign is computed in integer arithmetic when three conditions hold. First,
\(\rho>0\) and the change is non-zero. Second, \(\rho\), \(\tau/\Delta\) and the
entries of \(\tilde d\) are dyadic rationals with denominators at most
\(2^{24}\), and every intermediate integer is below \(2^{53}-1\). Third, if both
signs occur, the positive entries of \(\tilde d\) are equal and the negative
entries are equal in magnitude. Every row of table~\ref{tab:checks} satisfies
these conditions, so the boundary cases \(x=7\) and \(3x+y=24\) are decided
without a tolerance. A fixed floating-point tolerance alone cannot distinguish an excluded
point from every sufficiently close feasible point.

\paragraph{Temporal witnesses.}
For each feasible change in table~\ref{tab:checks}, the engine constructs
matrices satisfying~\eqref{eq:temporal}. The page reports their largest factor residual, the
ratio of the largest increment cost to \(M\) and a diagnostic status. The
\emph{Export record} action writes the matrices \(A_+,B_+,A_-,B_-\)
and the two readout scalars to \texttt{result.temporalWitness} as
\texttt{Ap}, \texttt{Bp}, \texttt{An}, \texttt{Bn} and \texttt{z}.
The allocation need not coincide with that in the proof of
theorem~\ref{thm:three}. For the half contraction the engine gives
\(a_+=7/8\), whereas the proof gives \(a_+=7/12\). Both allocations
are feasible. A witness passes when its largest factor residual is at most
\(10^{-9}\) and its largest increment cost is at most \((1+10^{-9})M\). In
addition, none of the four reported increment costs may fall below
\(-10^{-9}M\). All five decisions agree with the analytical predictions.

\end{document}